\documentclass[journal]{IEEEtran}
\usepackage{cite}
\usepackage{amsmath,amssymb,amsfonts}
\usepackage{mathtools}
\usepackage{algorithm}
\usepackage{algpseudocode}
\usepackage{graphicx}
\usepackage{textcomp}
\usepackage{booktabs}
\usepackage[table,dvipsnames,svgnames]{xcolor}
\usepackage{tikz}
\usepackage{subfig}
\usepackage{xurl}
\usetikzlibrary{positioning,arrows.meta,calc,patterns,shapes.geometric}
\tikzset{cGreen/.style={draw=green!60!black, fill=green!20}}

\newif\ifshowtikz
\showtikztrue

\newcommand{\showrev}{0} % changes of the current revision round, marked with \rv{...}
\newcommand{\shownb}{0}  % changes of the previous revision round, marked with \nb{...}
\DeclareRobustCommand{\rv}[1]{\ifnum\showrev=1 {\color{blue}#1}\else #1\fi}
\DeclareRobustCommand{\nb}[1]{\ifnum\shownb=1 {\color{blue}#1}\else #1\fi}

\usepackage{hyperref}            % load (almost) last
\hypersetup{hidelinks=true}

\begin{document}
\title{A Tight Tube MPC Framework via Robust Control Contraction Metrics Without Online Geodesics}
\author{Thomas O. de Jong and Mircea Lazar
\thanks{This research received no external funding. Corresponding author: Thomas O. de Jong.}
\thanks{T. O. de Jong and M. Lazar are with the Control Systems Group,
Department of Electrical Engineering, Eindhoven University of Technology,
5600 MB Eindhoven, The Netherlands (e-mail: t.o.d.jong@tue.nl;
m.lazar@tue.nl).}}

\maketitle

% preamble (skip any that are already defined)
\definecolor{cTrue}{rgb}{0.85,0.33,0.10}
\definecolor{cNom}{rgb}{0.30,0.55,0.85}
\definecolor{cTig}{rgb}{0.95,0.55,0.10}
\definecolor{cTerm}{rgb}{0.20,0.60,0.30}
\definecolor{cObs}{rgb}{0.85,0.85,0.85}

\let\proof\IEEEproof
\let\endproof\endIEEEproof
\newtheorem{theorem}{Theorem}
\newtheorem{problem}{Problem}
\newtheorem{lemma}{Lemma}
\newtheorem{proposition}{Proposition}
\newtheorem{corollary}{Corollary}
\newtheorem{definition}{Definition}
\newtheorem{remark}{Remark}
\newtheorem{assumption}{Assumption}
\newtheorem{example}{Example}

\newcommand{\col}{\operatorname{col}}
\newcommand{\diag}{\operatorname{diag}}
\newcommand{\gs}{\gamma^{\star}}
\newcommand{\gsd}{\gamma^{\star\prime}}

\begin{abstract}
Tube model predictive control (MPC) based on robust control contraction metrics (RCCMs) offers a convex synthesis of the ancillary feedback and the tube, which is attractive for nonlinear systems. For state-dependent metrics, \rv{however, the feedback} requires a minimizing geodesic between the nominal and the true state at every time instant, \rv{whose computation} is a nonconvex optimization problem. This paper presents a discrete-time RCCM-based tube MPC scheme that does not require online computation of geodesics. We show that the robust contraction property and the constraint tightening of discrete-time RCCMs hold along any piecewise continuously differentiable curve, with the same constants as for minimizing geodesics. \rv{This result allows for} a new initialization in which the nominal initial state is optimized along an admissible curve between the predicted and the measured state. We prove recursive feasibility, constraint satisfaction and input-to-state stability of the true nonlinear system \rv{in closed loop,} using standard nominal MPC terminal ingredients. A tightening-aware RCCM synthesis minimizes an upper bound on the constraint tightening\rv{. All} curves are obtained by energy comparisons with a straight line, so \rv{that} only the MPC problem is solved online. The approach is illustrated on a pendulum with a polynomial prediction model and on an omnidirectional robot with a learned bilinear Koopman model and obstacle constraints.
\end{abstract}


\section{Introduction}
\label{sec:introduction}
Model predictive control (MPC) is one of the few control methodologies that systematically handle hard state and input constraints, and it has a mature stability theory for both linear and nonlinear systems~\cite{morari1999model,bookRawlings2017,grune2016nonlinear,allgower2012nonlinear,MAYNE2000789}. Its performance, however, \rv{depends on the accuracy of the} prediction model. Recent advances in data-driven and learning-based MPC~\cite{hewing2020learning,verheijen2023handbook} replace first-principles models by models learned from measured data, such as behavioral (Hankel-matrix) representations for linear systems~\cite{coulson2019data,berberich2020data}. For nonlinear systems, examples include Koopman-based linear predictors~\cite{korda2018linear} and basis-function-based predictors~\cite{lazar2024basis}. Since such models are identified from sampled data, they are discrete-time by construction. \rv{Any} model, learned or not, differs from the true plant, and the resulting plant-model mismatch must be accounted for \rv{in the control design}. This motivates robust MPC frameworks that are formulated directly in discrete time.

The simplest approach is to ignore the mismatch and rely on the inherent
robustness of nominal MPC~\cite{scokaert1995stability,marruedo2002stability}\rv{.
For nonlinear MPC, however, this robustness may be absent}~\cite{GRIMM20041729}. \rv{A widely used alternative} is tube MPC~\cite{LANGSON2004125,mayne2005robust}, in which an ancillary feedback keeps the true state within a tube around the nominal predicted trajectory for all admissible disturbances. For nonlinear systems, the ancillary feedback has been realized by a second MPC~\cite{mayne2011tube} or derived from an offline-computed incremental Lyapunov function~\cite{Bayer2013,kohler2020computationally}. The former requires solving a second nonlinear optimal control problem online\rv{. For} the latter, constructing a suitable incremental Lyapunov function and feedback is challenging for general nonlinear systems.

Contraction theory~\cite{LOHMILLER1998683} addresses the latter limitation. It studies stability in terms of the convergence of neighboring trajectories, and control contraction metrics (CCMs)~\cite{manchester2017control} turn this differential viewpoint into a convex synthesis framework for stabilizing feedback design. CCM synthesis was extended to discrete-time systems in~\cite{wei2021control}. Robust control contraction metrics (RCCMs)~\cite{manchester2018robust} additionally provide an explicit disturbance gain, which makes them \rv{well suited as} certificates for tube-based robust control. Contraction-based tubes have been used for robust motion planning~\cite{singh2023robust} and for tube-based tracking~\cite{ZhaoGridding} and tube MPC~\cite{sasfi2023robust,YangCTubeDT2024}.

However, contraction-based tube MPC reintroduces the need for an additional online optimization. For state-dependent metrics, the contraction-based feedback is evaluated along a minimizing geodesic between the nominal and the true state, which must be computed at every time instant by solving a nonconvex optimization problem~\cite{leung2017nonlinear}. A constant metric \rv{reduces geodesics to} straight lines, but sacrifices the benefits of state-dependent metrics~\cite{leung2017nonlinear}. Realizations that avoid repeated geodesic computation have been proposed in continuous time~\cite{wang2020continuous} but, to the best of our knowledge, have not yet been used in tube MPC.

A prominent continuous-time \rv{contraction-based tube MPC scheme} is~\cite{sasfi2023robust}, which uses general CCMs to construct a homothetic tube and combines it with online model adaptation. In discrete time, \cite{wei2022discrete} approximates geodesic distances online on a precomputed graph, \cite{YangCTubeDT2024} establishes a robust contraction property by employing a constant metric, and \cite{higuchi2026bilinear,higuchi2026contractionbasedmodelpredictivecontrol} and our preliminary preprint~\cite{deJong2026tube} propose RCCM-based tube MPC for bilinear Koopman models. For state-dependent metrics, \rv{all of the above works} require a minimizing geodesic online, at every time instant. In this paper, we remove the need for online geodesics in discrete-time RCCM-based tube MPC with state-dependent metrics. The main contributions are \rv{as follows.}
\begin{enumerate}
\item[C1] \rv{We show that the robust contraction property and the constraint tightening of discrete-time RCCMs hold along any piecewise $C^1$ curve, with the same constants as for minimizing geodesics, and that propagating the Riemannian energy instead of the distance never yields a larger worst-case tube.}
\item[C2] We develop an RCCM-based tube MPC scheme in which the nominal initial state is optimized along an admissible curve between the predicted and the measured state, and prove recursive feasibility, constraint satisfaction and \rv{input-to-state stability (ISS)} of the true system in \rv{closed loop with the tube MPC controller}.
\item[C3] We propose a tightening-aware RCCM synthesis that minimizes an upper bound on the constraint tightening.
\item[C4] We derive a geodesic-free implementation in which all curves follow from energy comparisons with a straight line, so that only the tube MPC problem is solved online.
\end{enumerate}

% The remainder of this paper is organized as follows. After introducing the notation, Section~\ref{sec:problem} states the problem. Section~\ref{sec:contraction} recalls the required background on RCCMs and extends existing results to arbitrary piecewise $C^1$ curves. Section~\ref{sec:MPC} presents the RCCM-based tube MPC problem and proves recursive feasibility, constraint satisfaction and ISS of the true nonlinear system. Section~\ref{sec:RCCM_computation} presents the tightening-aware RCCM synthesis, and Section~\ref{sec:implementation} presents the geodesic-free implementation. Section~\ref{sec:example} applies the framework to the swing-up of a nonlinear pendulum, and Section~\ref{sec:conlcusions} concludes the paper.
 
\subsection*{Notations and basic definitions}
Let $\mathbb{R}$, $\mathbb{Z}$ and $\mathbb{N}$ denote the real numbers, integers and nonnegative integers, and let $\mathbb{R}_{\geq 0}:=[0,\infty)$ and $\mathbb{N}_{\geq 1}:=\mathbb{N}\setminus\{0\}$. Further, let $\mathbb{I}_{[a,b]} := \{i\in\mathbb{Z}\mid a\leq i \leq b\}$ denote the set of integer indices from $a$ to $b$, where $a,b\in\mathbb{Z}$. \rv{For column vectors $\xi_1,\dots,\xi_q$ with $q\in\mathbb{N}_{\geq1}$, we define} $\col(\xi_1,\dots,\xi_q):=\begin{bmatrix}
\xi_1^\top & \dots & \xi_q^\top    
\end{bmatrix}^\top$. For any vector $v \in\mathbb{R}^q$, we use $v_i$ to denote the $i$-th element of $v$. Inequalities between vectors are understood \rv{componentwise} and $\mathbf{1}$ denotes a vector of ones of appropriate dimension. The set of symmetric positive definite matrices of size $n \times n$ is $\mathbb{S}^+_n$. For symmetric matrices $A$ and $B$, $A\succeq B$ ($A\preceq B$) means that $A-B$ ($B-A$) is positive semidefinite, and $I_n$ denotes the $n\times n$ identity matrix. \rv{For $P\succeq0$, $P^{1/2}\succeq0$ denotes the unique symmetric positive semidefinite square root of $P$, and $P^{-1/2}:=(P^{1/2})^{-1}$ if $P\in\mathbb{S}^+_n$.} In symmetric block matrices, $*$ denotes the blocks that follow by symmetry. For $P\in\mathbb{S}^+_n$ and $z\in\mathbb{R}^n$, we write $\|z\|_P^2:=z^\top P z$. Unless stated otherwise, $\|\cdot\|:=\|\cdot\|_2$. For a finite sequence of vectors $e_a,\dots,e_b$ we write $\mathbf{e}_{[a,b]}:=\col(e_a,\dots,e_b)$ and $\|\mathbf{e}_{[a,b]}\|_\infty:=\max_{a\leq i\leq b}\|e_i\|$, with the convention $\|\mathbf{e}_{[a,b]}\|_\infty:=0$ if $a>b$. 

A continuous function \(\varrho:\mathbb{R}_{\geq 0}\rightarrow\mathbb{R}_{\geq 0}\) is a class-\(\mathcal{K}\) function if it is strictly increasing and \(\varrho(0)=0\). It is furthermore a class-\(\mathcal{K}_{\infty}\) function if $\lim_{s\rightarrow\infty}\varrho(s)=\infty$.
A continuous function $\beta:\mathbb{R}_{\geq 0}\times\mathbb{N}\rightarrow\mathbb{R}_{\geq 0}$ is a class-\(\mathcal{KL}\) function if \(\beta(s,t)\) is a class-\(\mathcal{K}\) function with respect to \(s\) for all fixed \(t\), it is non-increasing in \(t\) for all \(s\geq0\), and $\lim_{t\rightarrow\infty}\beta(s,t)=0,\quad \forall s\geq0$.

A curve $c:[0,1]\to\mathbb{R}^{q}$ is of class $C^1$ if $c\in C^1([0,1];\mathbb{R}^{q})$, \rv{that is,} $c'$ exists and is continuous on $[0,1]$. It is called smooth if $c\in C^\infty([0,1];\mathbb{R}^{q})$, \rv{that is,} $c^{(j)}$ exists and is continuous on $[0,1]$ for every $j\in\mathbb{N}$. A curve is called piecewise $C^1$ (respectively, piecewise smooth) if there is a finite partition $0=s_0<\cdots<s_{N_s}=1$ such that $c$ is continuous on $[0,1]$ and $c$ is $C^1$ (respectively, smooth) on each $(s_{i-1},s_i)$, with $c'$ (respectively, $c^{(j)}$ for every $j\in\mathbb{N}$) admitting continuous extensions to $[s_{i-1},s_i]$. For a piecewise $C^1$ curve $c$ we write $c'(s)=\frac{d c(s)}{d s}$, which is defined for all but finitely many $s\in[0,1]$.

For a set $\mathcal{S}\subseteq\mathbb{R}^n$, $\operatorname{conv}(\mathcal{S})$ denotes its convex hull\rv{, which is} the smallest convex set containing $\mathcal{S}$. For a polytope $\mathcal{P}\subset\mathbb{R}^n$, $\operatorname{vert}(\mathcal{P})$ denotes its set of vertices\rv{, which are} the points of $\mathcal{P}$ that cannot be written as a convex combination of two other points of $\mathcal{P}$.

\section{Problem formulation}
\label{sec:problem}
We consider the discrete-time nonlinear system
\begin{equation}\label{eqn:sys}
    x_{k+1} = f(x_k,u_k) + G w_k, \qquad k\in\mathbb{N},
\end{equation}
with state $x_k\in\mathbb{R}^{n_x}$, control input $u_k\in\mathbb{R}^{n_u}$, and additive disturbance $w_k\in\mathbb{R}^{n_w}$, subject to the constraints $x_k\in\mathbb{X}\subseteq\mathbb{R}^{n_x}$ and $u_k\in\mathbb{U}\subseteq\mathbb{R}^{n_u}$ for all $k\in\mathbb{N}$, where the system and sets satisfy the following assumptions.
\begin{assumption}\label{assm:model_differentiability}
The function $f:\mathbb{R}^{n_x}\times\mathbb{R}^{n_u}\to\mathbb{R}^{n_x}$ is
continuously differentiable on an open set $\mathcal{O}\supseteq\mathbb{X}\times\mathbb{U}$.
\end{assumption}

\begin{assumption}\label{assm:constraint_sets}
The sets
\begin{subequations}
\begin{align}
\mathbb{X}
&:= \left\{
x\in\mathbb{R}^{n_x}
\mid
h^x(x)\leq 0
\right\},\\
\mathbb{U}
&:= \left\{
u\in\mathbb{R}^{n_u}
\mid
h^u(u)\leq 0
\right\},
\end{align}
\end{subequations}
are compact, where $h^x:\mathbb{R}^{n_x}\to\mathbb{R}^{N_x}$ and
$h^u:\mathbb{R}^{n_u}\to\mathbb{R}^{N_u}$, with $N_x,N_u\in\mathbb{N}_{\geq1}$,
are continuously differentiable on the projections of $\mathcal{O}$ onto $\mathbb{R}^{n_x}$ and $\mathbb{R}^{n_u}$.
\end{assumption}

We denote the gradients of the $j$-th state and input constraint by
\begin{align}
    H^x_j(x):= \frac{\partial h^x_j}{\partial x}\ \bigg\vert_{x}, \quad H^u_j(u):= \frac{\partial h^u_j}{\partial u}\bigg\vert_{u}.
\end{align}

The disturbance $w_k$ is unknown but bounded componentwise, \rv{that is,}
$w_k\in\mathbb{W}$ for all $k\in\mathbb{N}$ with
\begin{equation}\label{eqn:disturbance_bounds}
    \mathbb{W} := \big\{ w\in\mathbb{R}^{n_w} \;\big|\; |w_i|\leq \bar{w}_i,\ i=1,\dots,n_w \big\},
\end{equation}
where $\bar w:=\col(\bar w_1,\dots,\bar w_{n_w})\in\mathbb{R}^{n_w}_{\ge0}$. The corresponding nominal system, which is used for prediction, is
\begin{equation}\label{eqn:nom}
    \bar{x}_{k+1} = f(\bar{x}_k,\bar{u}_k).
\end{equation}
In particular, $Gw_k$ may represent the mismatch $Gw_k = f_{\text{true}}(x_k,u_k) - f(x_k,u_k)$ between the true system and \rv{a nominal model $f$, which may be learned from data. In this case,} $G$ and $\bar w$ are chosen such that this mismatch satisfies \eqref{eqn:disturbance_bounds} for all $(x,u)\in\mathbb{X}\times\mathbb{U}$. The nominal \rv{model is assumed to be} known and satisfies the following assumption.
\begin{assumption}\label{assm:reference}
The reference $(r^x,r^u)\in\mathbb{R}^{n_x}\times\mathbb{R}^{n_u}$ is a steady
state of the nominal model, \rv{that is,} $r^x=f(r^x,r^u)$.
\end{assumption}

\subsection{Problem statement}
Consider the uncertain system~\eqref{eqn:sys} with unknown\rv{, componentwise} bounded disturbance~\eqref{eqn:disturbance_bounds}, and suppose that a nominal model $f$ satisfying Assumption~\ref{assm:model_differentiability} is available. Given the constraint sets $\mathbb{X}$ and $\mathbb{U}$ in Assumption~\ref{assm:constraint_sets} and a reference $(r^x,r^u)$ satisfying Assumption~\ref{assm:reference}, the goal is to design a tube MPC scheme based on the nominal model and robust control contraction metrics\rv{. When the tube MPC control action is applied to the true system, the resulting closed-loop system must have the following guarantees.}
\begin{enumerate}
    \item[(i)] recursive feasibility of the MPC optimization problem;
    \item[(ii)] constraint satisfaction, \rv{that is,} $(x_k,u_k)\in\mathbb{X}\times\mathbb{U}$ for all $k\in\mathbb{N}$;
    \item[(iii)] ISS of the closed loop with respect to $r^x$, \rv{which means that} $x_k$ converges to a neighborhood of $r^x$ whose size scales with the disturbance bound.
\end{enumerate}

\section{Robust Contraction Along Arbitrary Curves}\label{sec:contraction}
We first recall the required notions from Riemannian geometry and RCCMs~\cite{manchester2018robust,wei2021control}. We then show that the robust contraction and constraint satisfaction
results of~\cite{sasfi2023robust,YangCTubeDT2024}, stated for minimizing geodesics, hold along arbitrary piecewise $C^1$ curves, which enables the online geodesic-free implementation in Section~\ref{sec:implementation}.

\subsection{Background on Robust Control Contraction Metrics}\label{sec:rccm_background}
Since all metrics in this paper are defined on an open set $\Omega\subseteq \mathbb{R}^{n_x}$,
we state the required notions from Riemannian geometry directly
for $\Omega$, see~\cite{lee2018introduction} for the
general definitions.

\begin{definition}\label{def:riemannian_metric}
Let $\Omega\subseteq{\mathbb{R}^{n_x}}$ be open and identify the tangent space of $\Omega$ at each $x\in\Omega$ with $\mathbb{R}^{n_x}$. A Riemannian metric on $\Omega$ is a map $g$ that assigns to each $x\in\Omega$ an inner product $g_x:\mathbb{R}^{n_x}\times\mathbb{R}^{n_x}\to\mathbb{R}$, such that $g_x$ depends smoothly on $x$. Equivalently, there exists a smooth function $M:\Omega\to\mathbb{S}^+_{n_x}$ such that
\begin{equation}\label{eq:riemannian_manifold}
g_x(\xi_1,\xi_2)=\xi_1^\top M(x)\,\xi_2,
\qquad \forall\, x\in\Omega,\xi_1,\xi_2\in\mathbb{R}^{n_x}.
\end{equation}
The pair $(\Omega, g)$ is then a Riemannian manifold. Since $g$ is
fully characterized by $M$, we follow common practice and, with slight abuse
of terminology, refer to $M$ itself as the contraction metric.
\end{definition}

\begin{assumption}\label{assm:metric_bounds}
There exist $0<\underline{m}\le\overline{m}$ such that the contraction
metric $M$ in \eqref{eq:riemannian_manifold} satisfies
\begin{subequations}\label{eq:metric_bounds}
\begin{align}
\underline{m}\, I_{n_x} &\preceq M(x), && \forall x\in\mathbb{X}, \label{eq:metric_lower}\\
M(x) &\preceq \overline{m}\, I_{n_x}, && \forall x\in\mathbb{X}_{\mathrm M}, \label{eq:metric_upper}
\end{align}
\end{subequations}
where $\mathbb{X}_{\mathrm M}\subseteq\mathbb{R}^{n_x}$ is a \nb{compact} convex set with
$\mathbb{X}\cup\{f(x,u)+Gw \mid (x,u,w)\in\mathbb{X}\times\mathbb{U}\times\mathbb{W}\}\subseteq\mathbb{X}_{\mathrm M}$,
\rv{for example} a box.
\end{assumption}
Here, $\Omega$ in Definition~\ref{def:riemannian_metric} is an open set with
$\mathbb{X}_{\mathrm M}\subseteq\Omega$.

\begin{definition}\label{def:length_energy_distance}
The following definitions are based on \cite[Ch.~2]{lee2018introduction} and \cite{manchester2017control}.
For $x,z\in\Omega$, let $\Gamma(x,z)$ denote the set of piecewise
$C^1$ curves $c:[0,1]\to\Omega$ with $c(0)=x$ and $c(1)=z$. For
$c\in\Gamma(x,z)$, the Riemannian length $L(c)$ and the Riemannian
energy $E(c)$ are defined as
\begin{subequations}
    \begin{align}
        L(c) &:= \int_0^1 \sqrt{c'(s)^\top M(c(s))\, c'(s)}\, ds, \label{eqn:riemannian_length} \\
        E(c) &:= \int_0^1 c'(s)^\top M(c(s))\, c'(s)\, ds. \label{eqn:riemannian_energy}
    \end{align}
\end{subequations}
The Riemannian distance between $x,z\in\Omega$ is defined as
\begin{equation}\label{eqn:geodesic_1}
    d(x,z) := \inf_{c\in\Gamma(x,z)} L(c).
\end{equation}
\end{definition}

Taking the infimum in \eqref{eqn:geodesic_1} over piecewise smooth curves,
as in \cite{manchester2017control}, gives the same
distance by a standard density argument. We allow piecewise $C^1$ curves
since curves propagated through the $C^1$ model $f$ are in general not
smooth. Curves that attain the infimum in \eqref{eqn:geodesic_1} are
characterized as follows.

\begin{definition}\label{def:min_geodesic}
Let $x,z\in\Omega$. A curve $\gs\in\Gamma(x,z)$ is called a
minimizing geodesic segment from $x$ to $z$ if $\gs$ is smooth,
$L(\gs)=d(x,z)$, and $\gs$ has constant speed, \rv{that is,} there exists
$C_{\gs}\geq 0$ such that
\begin{equation}\label{eqn:constant_speed}
\gsd(s)^\top M(\gs(s))\,\gsd(s)=C_{\gs},\qquad \forall s\in[0,1].
\end{equation}
\end{definition}

By the definition \eqref{eqn:geodesic_1} of $d$ as an infimum and the
Cauchy--Schwarz inequality, for all $x,z\in\Omega$, every curve
$c\in\Gamma(x,z)$ satisfies
\begin{equation}\label{eqn:length_energy_bound}
d(x,z) \le L(c) \le \sqrt{E(c)}.
\end{equation}
\rv{Hence, the energy of any curve between two points upper bounds their squared distance.}
On $\Omega$, a minimizing geodesic segment need not exist.
If a minimizing geodesic segment $\gs$ exists, then
\eqref{eqn:constant_speed} gives
$d(x,z)=L(\gs)=\sqrt{E(\gs)}$, \rv{so that}
\eqref{eqn:length_energy_bound} holds with equality for $c=\gs$.
The proposed scheme and its guarantees do not require minimizing geodesics to exist\rv{, which} are used only to relate our results to the geodesic-based setting.

\rv{Next, we state the RCCM condition in terms of} the dual metric $W(x):=M^{-1}(x)$, which is smooth and, by Assumption~\ref{assm:metric_bounds}, satisfies
$\overline{m}^{-1}I_{n_x}\preceq W(x)\preceq \underline{m}^{-1}I_{n_x}$
for all $x\in\mathbb{X}$.
\begin{assumption}\label{assumption:1}
There exist a continuous function $Y:\mathbb{R}^{n_x}\rightarrow \mathbb{R}^{n_u\times n_x}$, a contraction rate 
\(\alpha\in(0,1)\) and a disturbance gain $D\in\mathbb{R}^{n_w\times n_w}$ with $D\succeq0$ such that, for all $x\in\mathbb{X}$, $u\in\mathbb{U}$ and $w \in\mathbb{W}$, it holds that
\begin{equation}\label{eqn:metric_inequality}
{\setlength{\arraycolsep}{2.5pt}
\begin{bmatrix}
    W(f(x,u) + Gw) & A(x,u) W(x) + B(x,u)Y(x) & G \\
    * & (1-\alpha) W(x)  & 0 \\
    * & * & D
\end{bmatrix}}
\succeq 0,
\end{equation}
where 
\begin{align}\label{eqn:differential_dynamics}
    A(x,u) := \frac{\partial f(x,u)}{\partial x}, \quad B(x,u) := \frac{\partial f(x,u)}{\partial u},
\end{align}
denote the Jacobian matrices of the model dynamics with respect to the state and input, respectively. 
\end{assumption}

Inequality~\eqref{eqn:metric_inequality} evaluates $W=M^{-1}$ at
$f(x,u)+Gw\in\mathbb{X}_{\mathrm M}$, which may lie outside $\mathbb{X}$. By
Assumption~\ref{assm:metric_bounds}, $W$ is positive definite there.

Given $W$ and $Y$ in Assumption~\ref{assumption:1}, we define the local feedback $K(x):=Y(x)W^{-1}(x)$, $x\in\Omega$, which is continuous. Given $x,z\in\Omega$ and an input reference $v\in\mathbb{R}^{n_u}$, let $\gamma\in\Gamma(z,x)$. Integration of the local feedback $K$ along the curve $\gamma(s)$ yields the \rv{input curve and the applied input as}
\begin{subequations}\label{eqn:controller}
\begin{align}
 \gamma^u(s)
&:= v +
\int_0^s
K(\gamma(\sigma))
\gamma'(\sigma)\,d\sigma, \label{eqn:feedback_1}
\\
\kappa(z,x,v)
&:=  \gamma^u(1).  \label{eqn:feedback_2}
\end{align}    
\end{subequations}
Thus, $\gamma(0)=z$, $\gamma(1)=x$, $\gamma^u(0)=v$, and $\gamma^u$ is continuous and piecewise $C^1$ with $(\gamma^u)'(s) = K(\gamma(s)) \gamma'(s)$ for all but finitely many $s \in [0,1]$. A common choice for $\gamma$ is a minimizing geodesic segment $\gs$, but this is not necessary\rv{, as shown in Section~\ref{sec:contraction_curves}. The input} $\kappa(z,x,v)$ depends on the curve $\gamma$ along which \eqref{eqn:feedback_1} is evaluated.

The functions $W$ and $Y$ are synthesized offline in Section~\ref{sec:RCCM_computation}.

\subsection{Robust Contraction Along Arbitrary Curves}\label{sec:contraction_curves}
The following proposition, adapted from~\cite[Prop.~5]{sasfi2023robust} to arbitrary curves, guarantees that a curve $\gamma\in\Gamma(z,x)$ of sufficiently small length and the associated input curve $\gamma^u$ in~\eqref{eqn:feedback_1} remain in $\mathbb{X}\times\mathbb{U}$, where~\eqref{eqn:metric_inequality} holds. For this purpose, we write the constraints in Assumption~\ref{assm:constraint_sets} jointly as $h(x,u):=\col\big(h^x(x),h^u(u)\big)\leq0$ with $r:=N_x+N_u$ components $h_j$, $j\in\mathbb{I}_{[1,r]}$. 

\begin{proposition}\label{prop:Constraint_satisfaction}
    Suppose Assumptions~\ref{assm:constraint_sets} and \ref{assumption:1} hold. \rv{Let $x,z\in\Omega$, $v\in\mathbb{R}^{n_u}$ and let the curve $\gamma\in\Gamma(z,x)$ satisfy}
    \begin{subequations}
     \begin{align}
        & h_j(z,v) + c_j L(\gamma) \leq 0, \quad j\in\mathbb{I}_{[1,r]}, \label{eqn:constraints_tightening}\\
        & c_j \geq \max_{(\xi,\mu)\in\mathbb{X}\times\mathbb{U}}\left\|\left( \tfrac{\partial h_j}{\partial x}\Big|_{(\xi,\mu)} + \tfrac{\partial h_j}{\partial u}\Big|_{(\xi,\mu)} K(\xi)  \right) M^{-\frac{1}{2}}(\xi) \right\|,\label{eqn:constraints_tightening_b}
    \end{align}
    \end{subequations}
    with $c_j>0$ for all $j\in\mathbb{I}_{[1,r]}$. \rv{Then} 
    $$
    \left(\gamma(s),\gamma^u(s)\right) \in\mathbb{X}\times \mathbb{U}, \quad s\in[0,1], 
    $$
    with $\gamma^u$ according to \eqref{eqn:feedback_1}.
\end{proposition}
\begin{proof}
By~\eqref{eqn:constraints_tightening}, $h_j(z,v)\leq0$ for all $j\in\mathbb{I}_{[1,r]}$, \rv{that is,} $(\gamma(0),\gamma^u(0))=(z,v)\in\mathbb{X}\times \mathbb{U}$. Suppose, for contradiction, that $(\gamma(\hat s),\gamma^u(\hat s))\notin\mathbb{X}\times \mathbb{U}$ for some $\hat{s}\in(0,1]$. Since $h(\gamma(s),\gamma^u(s))$ is continuous w.r.t.\ $s$, there exists an $\bar{s}\in[0,\hat{s})$ such that $(\gamma(s),\gamma^u(s))\in\mathbb{X}\times \mathbb{U}$, $s\in[0,\bar{s}]$, and $\max_{j\in\mathbb{I}_{[1,r]}}h_j(\gamma(\bar{s}),\gamma^u(\bar{s}))=0$. Since the pair $(\gamma,\gamma^u)$ is not constant on $[\bar s,\hat s]$ and $(\gamma^u)'=K(\gamma)\gamma'$ by~\eqref{eqn:feedback_1}, $\gamma$ is not constant on $[\bar s,\hat s]$. Hence, since $\gamma(s) \in \Omega$ and $M \succ 0$ on $\Omega$,
\begin{align*}
&L(\gamma) \\
&\overset{\eqref{eqn:riemannian_length}}{=} \int_0^{\bar s}\big\|M^{\frac12}(\gamma(s))\gamma'(s)\big\|\,ds + \int_{\bar s}^{1}\big\|M^{\frac12}(\gamma(s))\gamma'(s)\big\|\,ds\\
&> \int_0^{\bar s}\big\|M^{\frac12}(\gamma(s))\gamma'(s)\big\|\,ds.
\end{align*}
The gradient theorem yields, for all $j\in\mathbb{I}_{[1,r]}$,
\begin{align*}
    &h_j\big(\gamma(\bar{s}),\gamma^u(\bar{s})\big)-h_j(z,v) =\int_0^{\bar{s}}\frac{d}{ds}h_j\big(\gamma(s),\gamma^u(s)\big)\,ds\\
   &=\int_0^{\bar{s}}\Big(\tfrac{\partial h_j}{\partial x}\Big|_{(\gamma(s),\gamma^u(s))}
+\tfrac{\partial h_j}{\partial u}\Big|_{(\gamma(s),\gamma^u(s))}K(\gamma(s))\Big)\gamma'(s)\,ds\\
    &\overset{\eqref{eqn:constraints_tightening_b}}{\leq} c_j\int_0^{\bar{s}}\big\|M^{\frac12}(\gamma(s))\,\gamma'(s)\big\|\,ds
    < c_j L(\gamma) \\&\overset{\eqref{eqn:constraints_tightening}}{\leq}-h_j(z,v),
\end{align*}
where the strict inequality uses $c_j>0$. Hence $\max_{j\in\mathbb{I}_{[1,r]}}h_j(\gamma(\bar{s}),\gamma^u(\bar{s}))<0$, which is a contradiction.
\end{proof}

The proof follows~\cite[Prop.~5]{sasfi2023robust} with $d(z,x)$ replaced by $L(\gamma)$. Since a general curve need not have constant speed, the strict inequality requires the argument on $[\bar s,\hat s]$, and $c_j>0$ is needed since the maximum in~\eqref{eqn:constraints_tightening_b} is only taken over $\mathbb{X}\times\mathbb{U}$. Since $d(z,x)\le L(\gamma)$, with equality for a minimizing geodesic, the original result is recovered as a special case.

\begin{remark}\label{rem:constraint_prop}
Since $h^x$ does not depend on $u$ and $h^u$ does not depend on $x$, the constants in~\eqref{eqn:constraints_tightening_b} reduce to
\begin{align*}
    &c^x_j\geq\max_{x\in\mathbb{X}}\Big\|H^x_j(x) M^{-\frac12}(x)\Big\|,\\
    &c^u_j\geq\max_{(x,u)\in\mathbb{X}\times \mathbb{U}}\Big\| H^u_j(u) K(x)M^{-\frac12}(x)\Big\|,
\end{align*}
where $c^x := \col(c^x_1, \dots, c^x_{N_x})$ and $c^u := \col(c^u_1, \dots, c^u_{N_u})$ with $c_j^x>0$ for all $j\in\mathbb{I}_{[1,N_x]}$ and $c_j^u>0$ for all $j\in\mathbb{I}_{[1,N_u]}$.
\end{remark}

Next, we state the robust contraction property of~\cite[Theorem~1]{YangCTubeDT2024} for arbitrary piecewise $C^1$ curves. It is stated there for minimizing geodesics, but the energy inequality in its proof holds along any such curve. We also replace the scalar gain $\nu I$ by a matrix $D\in\mathbb{R}^{n_w\times n_w}$, so that the robustness margin can be tailored to each disturbance component.

\begin{theorem}\label{thrm:robust_contraction}
Suppose that Assumptions~\ref{assm:model_differentiability}, \ref{assm:constraint_sets},
 \ref{assm:metric_bounds} and \ref{assumption:1} hold. At time instant $k$, let $\bar{x}_k,x_k\in\mathbb{R}^{n_x}$, $\bar{u}_k\in\mathbb{R}^{n_u}$ and $w_k\in\mathbb{W}$. Let $\gamma_k\in\Gamma(\bar{x}_k,x_k)$ and let $\gamma_k^u$ be the corresponding input curve \eqref{eqn:feedback_1} with $v=\bar{u}_k$, and let $u_k:=\kappa(\bar{x}_k,x_k,\bar{u}_k)=\gamma^u_k(1)$. Let
\[
\bar{x}_{k+1}=f(\bar{x}_k,\bar{u}_k),\qquad x_{k+1}=f(x_k,u_k)+Gw_k.
\]
Suppose that $(\gamma_k(s),\gamma_k^u(s))\in\mathbb{X}\times\mathbb{U}$ for all $s\in[0,1]$. Then the propagated curve
\begin{align}\label{eqn:propagated_curve}
\begin{split}
\gamma^{\mathrm{p}}_{k+1}(s)&:=f\big(\gamma_k(s),\gamma^u_k(s)\big)+ s G w_k,\quad s\in[0,1],
\end{split}
\end{align}
\nb{satisfies $\gamma^{\mathrm{p}}_{k+1}\in\Gamma(\bar{x}_{k+1},x_{k+1})$, $\gamma^{\mathrm{p}}_{k+1}(s)\in\mathbb{X}_{\mathrm M}$ for all $s\in[0,1]$, and}
\begin{align}\label{eqn:robust_property}
E(\gamma^{\mathrm{p}}_{k+1})
\leq
(1-\alpha)E(\gamma_k)
+  w_k^\top D\, w_k.
\end{align}
\end{theorem}

\begin{proof}
See Appendix~\ref{app:Theorem1}.
\end{proof}

Since~\eqref{eqn:robust_property} holds with the same $\alpha$ and $D$ for every curve, \rv{the contraction property is not weakened by using curves other than geodesics. The} distance-based property of~\cite{YangCTubeDT2024} is recovered for a minimizing geodesic, as stated next.

\begin{corollary}\label{cor:geodesic}
Suppose that a minimizing geodesic segment from $\bar x_k$ to $x_k$
exists and that the hypotheses of Theorem~\ref{thrm:robust_contraction}
hold with $\gamma_k$ equal to this segment. Then
\begin{equation}\label{eqn:robust_property_distance}
d(\bar x_{k+1},x_{k+1})^2 \le (1-\alpha)\, d(\bar x_k,x_k)^2
+ w_k^\top D\, w_k .
\end{equation}
\end{corollary}
\begin{proof}
By \eqref{eqn:length_energy_bound},
$d(\bar x_{k+1},x_{k+1})^2\le E(\gamma^{\mathrm p}_{k+1})$,
since $\gamma^{\mathrm p}_{k+1}\in\Gamma(\bar x_{k+1},x_{k+1})$, and
$E(\gamma_k)=d(\bar x_k,x_k)^2$, since
\eqref{eqn:length_energy_bound} holds with equality for minimizing
geodesics. Inserting both into \eqref{eqn:robust_property} gives
\eqref{eqn:robust_property_distance}.
\end{proof}

A worst-case tube size follows from the fixed point of \eqref{eqn:robust_property}\rv{, which can be} propagated either in energy or, after taking square roots, \rv{in length, as in~\cite{sasfi2023robust,higuchi2026contractionbasedmodelpredictivecontrol}, where contraction and disturbance are bounded separately.} \rv{The next lemma relates the two propagations.}

\rv{\begin{lemma}\label{lem:energy_vs_length}
Suppose that Assumption~\ref{assm:metric_bounds} holds, let
$K:\mathbb{R}^{n_x}\to\mathbb{R}^{n_u\times n_x}$ be continuous, and suppose
that there exist $\rho_c\in(0,1)$ and $D_0\succeq0$ such that, for all
$(x,u,w)\in\mathbb{X}\times\mathbb{U}\times\mathbb{W}$, with
$x^+:=f(x,u)+Gw$ and $A_{\mathrm{cl}}:=A(x,u)+B(x,u)K(x)$,
\begin{equation}\label{eqn:length_bounds}
A_{\mathrm{cl}}^\top M(x^+)\,A_{\mathrm{cl}}\preceq(1-\rho_c)\,M(x),
\qquad
G^\top M(x^+)\,G\preceq D_0 .
\end{equation}
Let $g:=\max_{w\in\mathbb{W}}(w^\top D_0\,w)^{1/2}$ and let
$\delta_{\mathrm L}:=g/(1-\sqrt{1-\rho_c})$ be the fixed point of the length
recursion $\delta^+=\sqrt{1-\rho_c}\,\delta+g$. Then
Assumption~\ref{assumption:1} holds with $Y:=KW$,
$\alpha:=1-\sqrt{1-\rho_c}$ and $D:=D_0/\alpha$, and
$\delta_{\mathrm E}:=(\max_{w\in\mathbb{W}}w^\top Dw/\alpha)^{1/2}=\delta_{\mathrm L}$.
\end{lemma}
\begin{proof}
Since $W(x^+)\succ0$, the steps in Appendix~\ref{app:Theorem1} show
that~\eqref{eqn:metric_inequality} is equivalent to
$\|A_{\mathrm{cl}}v+G\tilde w\|^2_{M(x^+)}\le(1-\alpha)\|v\|^2_{M(x)}
+\tilde w^\top D\,\tilde w$ for all $v\in\mathbb{R}^{n_x}$ and $\tilde w\in\mathbb{R}^{n_w}$. With
$1+\varepsilon:=(1-\rho_c)^{-1/2}$, Young's inequality
and~\eqref{eqn:length_bounds} give
\begin{equation*}
\begin{aligned}
&\|A_{\mathrm{cl}}v+G\tilde w\|^2_{M(x^+)}\\
&\le(1+\varepsilon)(1-\rho_c)\|v\|^2_{M(x)}
+(1+\varepsilon^{-1})\,\tilde w^\top D_0\,\tilde w\\
&=(1-\alpha)\|v\|^2_{M(x)}+\tilde w^\top D\,\tilde w .
\end{aligned}
\end{equation*}
Hence $\delta_{\mathrm E}^2=g^2/\alpha^2=\delta_{\mathrm L}^2$.
\end{proof}
Lemma~\ref{lem:energy_vs_length} covers length-based tubes with separate
contraction and disturbance bounds, as
in~\cite{sasfi2023robust,higuchi2026contractionbasedmodelpredictivecontrol},
in the worst case. Any $M$ and $K$ that certify such a tube
satisfy~\eqref{eqn:metric_inequality} with the same worst-case tube size. The
energy-based tube can be smaller, since the proof bounds the cross term
$2v^\top A_{\mathrm{cl}}^\top M(x^+)G\tilde w$ in the worst case. For
instance, if $A_{\mathrm{cl}}^\top M(x^+)G=0$,
then~\eqref{eqn:metric_inequality} holds with $\alpha=\rho_c$, $D=D_0$, and
$\delta_{\mathrm L}/\delta_{\mathrm E}=\sqrt{\rho_c}/(1-\sqrt{1-\rho_c})>1$.
For general $(\alpha,D)$ in Assumption~\ref{assumption:1}, we therefore
propagate the energy and define the worst-case tube size as}
\begin{align}\label{eqn:tightening_constant}
    \delta_{\max} := \sqrt{b_w/\alpha},\qquad
    b_w:=\max_{w\in\mathbb{W}}w^\top D\,w,
\end{align}
where $b_w$ exists since $\mathbb{W}$ is compact, and $b_w\ge0$ since $D\succeq0$.

\section{RCCM-Based Tube MPC}\label{sec:MPC} 
Using these results, we formulate an RCCM-based setpoint-tracking MPC scheme and prove recursive feasibility, constraint satisfaction and ISS of the true system.

\begin{figure*}[t]
\centering
\resizebox{\textwidth}{!}{%
  \ifshowtikz% Illustration of the RCCM-based tube MPC at times k, k+1, k+2:
% initialization curves gamma^init and tails gamma^tail.
% Requires: \usepackage{tikz}, \usetikzlibrary{arrows.meta,patterns,calc,shapes.geometric,positioning}
\definecolor{cNom}{RGB}{0,114,178}    % nominal quantities (nominal model f)
\definecolor{cTrue}{RGB}{213,94,0}    % true system f + w
\definecolor{cFb}{RGB}{204,121,167}   % tail gamma^tail
\definecolor{cInit}{RGB}{0,158,115}   % initialization curve gamma^init
\definecolor{cTerm}{RGB}{119,172,48}  % terminal set (same green as simulation plot)
\begin{tikzpicture}[>=Stealth, font=\small,
    nom/.style={circle, fill=cNom, inner sep=1.7pt},
    tru/.style={circle, fill=cTrue, inner sep=1.7pt},
    pred/.style={circle, draw=cNom, fill=white, line width=0.6pt, inner sep=1.3pt},
    tube/.style={draw=cNom!70, fill=cNom!7, line width=0.6pt},
    flownom/.style={->, cNom, densely dotted, line width=1pt},
    flowtrue/.style={->, cTrue, densely dotted, line width=1pt},
    init/.style={cInit, line width=1.8pt},                                 % initialization curve (full)
    fb/.style={cFb, line width=1.2pt, dash pattern=on 3.5pt off 2.2pt}]    % tail (dashed, green visible)

  % ---------------- geometry ----------------
  \def\R{1.5}    % delta_max
  \def\yax{-1.75}% time axis
  % Z = xbar*_{0|.} lies on the initialization curve (at s = s*), P = predicted state xbar*_{1|.} (s = 0)
  \coordinate (P0) at (-0.02,-0.638); \coordinate (Z0) at (0,0);          \coordinate (X0) at (0.8,0.95);
  \coordinate (P1) at (4.98,0.42);    \coordinate (Z1) at (5.000,1.058);  \coordinate (X1) at (5.6,1.75);
  \coordinate (P2) at (10.18,0.64);   \coordinate (Z2) at (10.293,1.066); \coordinate (X2) at (10.85,1.33);
  \coordinate (R)  at (15.0,0.15);

  % ---------------- state constraints ----------------
  \fill[pattern=north east lines, pattern color=black!35] (-2.0,2.75) rectangle (16.6,3.0);
  \draw[black!75, line width=0.7pt] (-2.0,2.75) -- (16.6,2.75);
  \node[below left] at (16.6,2.75) {$\partial\mathbb{X}$};
  \draw[<->, black!60] (-1.7,1.2) -- (-1.7,2.75) node[midway, right] {$c^x\delta_{\max}$};

  % ---------------- terminal set and reference ----------------
  \draw[cTerm, line width=0.7pt, fill=cTerm!15] (R) ellipse (1.35 and 0.95);
  \node[cTerm!80!black] at ($(R)+(0.75,-0.5)$) {$\mathbb{X}_T$};
  \node[star, star points=5, star point ratio=2.3, fill=black, inner sep=1.2pt] at (R) {};
  \node[above=2pt] at (R) {$r^x$};

  % ---------------- tubes ----------------
  \foreach \Z in {Z0,Z1,Z2} \draw[tube] (\Z) circle (\R);

  % ---------------- tightened constraint (drawn on top of the tubes) ----------------
  \draw[black!60, dashed, line width=0.6pt] (-2.0,1.2) -- (16.6,1.2);
  \node[below left, black!70] at (16.6,1.2) {$\partial\bar{\mathbb{X}}$};

  % ---------------- nominal prediction at time k (faint) ----------------
  \draw[cNom!45, densely dotted, line width=0.8pt]
        (P1) .. controls (4.95,-0.8) and (6.6,-1.2) .. (8.2,-1.2)
             .. controls (10.0,-1.2) and (12.4,-0.6) .. (13.9,-0.1);
  \node[pred, draw=cNom!50] at (8.2,-1.2) {};
  \node[pred, draw=cNom!50] at (13.9,-0.1) {};
  \node[cNom!75, font=\footnotesize, below] at (8.2,-1.25) {$\bar x^*_{2|k}$};
  \node[cNom!75, font=\footnotesize, below left=0pt and 0pt] at (13.85,-0.15) {$\bar x^*_{N|k}$};

  % ---------------- dynamics ----------------
  \draw[flownom] (Z0) to[bend right=12] node[pos=0.5, below] {$f$} (P1);
  \draw[flownom] (Z1) to[bend right=12] node[pos=0.5, below] {$f$} (P2);
  \draw[flowtrue] (X0) to[bend left=4] node[pos=0.45, above] {$f+Gw_k$} (X1);
  \draw[flowtrue] (X1) to[bend left=4] node[pos=0.4, above] {$f+Gw_{k+1}$} (X2);

  % ---------------- curves ----------------
  % green = initialization curve from xbar*_{1|.} (s=0) to x (s=1);
  % pink dashed (on top) = tail from xbar*_{0|.} = gamma^init(s*) to x
  % time k
  \draw[init] (-0.020,-0.638) .. controls (-0.064,-0.402) and (-0.058,-0.189) .. (0,0)
                              .. controls (0.110,0.390) and (0.380,0.700) .. (0.800,0.950);
  \draw[fb]   (0,0) .. controls (0.110,0.390) and (0.380,0.700) .. (0.800,0.950);
  \node[cInit, font=\footnotesize, anchor=east] at (-0.10,-0.36) {$\gamma^{\mathrm{init}}_{k}$};
  \node[cFb, font=\footnotesize, anchor=south east] at (0.22,0.55) {$\gamma^{\mathrm{tail}}_{k}$};
  % time k+1
  \draw[init] (4.980,0.420) .. controls (4.936,0.656) and (4.942,0.869) .. (5.000,1.058)
                            .. controls (5.086,1.342) and (5.286,1.573) .. (5.600,1.750);
  \draw[fb]   (5.000,1.058) .. controls (5.086,1.342) and (5.286,1.573) .. (5.600,1.750);
  \node[cInit, font=\footnotesize, anchor=east] at (4.88,0.72) {$\gamma^{\mathrm{init}}_{k+1}$};
  \node[cFb, font=\footnotesize, anchor=west] at (5.33,1.45) {$\gamma^{\mathrm{tail}}_{k+1}$};
  % time k+2
  \draw[init] (10.180,0.640) .. controls (10.183,0.816) and (10.221,0.958) .. (10.293,1.066)
                             .. controls (10.401,1.230) and (10.587,1.317) .. (10.850,1.330);
  \draw[fb]   (10.293,1.066) .. controls (10.401,1.230) and (10.587,1.317) .. (10.850,1.330);
  \node[cInit, font=\footnotesize, anchor=east] at (10.12,0.92) {$\gamma^{\mathrm{init}}_{k+2}$};

  % ---------------- points ----------------
  \foreach \Z in {Z0,Z1,Z2} \node[nom] at (\Z) {};
  \foreach \P in {P0,P1,P2} \node[pred] at (\P) {};
  \foreach \X in {X0,X1,X2} \node[tru] at (\X) {};

  % ---------------- labels ----------------
  \node[cNom, anchor=north west, font=\footnotesize] at ($(Z0)+(0.1,0.0)$) {$\bar x^*_{0|k}$};
  \node[cNom, anchor=north west, font=\footnotesize] at ($(Z1)+(0.1,0.0)$) {$\bar x^*_{0|k+1}$};
  \node[cNom, anchor=north west] at ($(Z2)+(0.12,-0.1)$) {$\bar x^*_{0|k+2}$};
  \node[cNom, anchor=north west, font=\footnotesize] at ($(P0)+(0.08,-0.02)$) {$\bar x^*_{1|k-1}$};
  \node[cNom, anchor=north west, font=\footnotesize] at ($(P1)+(0.08,-0.02)$) {$\bar x^*_{1|k}$};
  \node[cNom, anchor=north west, font=\footnotesize] at ($(P2)+(0.06,-0.06)$) {$\bar x^*_{1|k+1}$};
  \node[cTrue, below right=0pt and 1pt] at (X0) {$x_k$};
  \node[cTrue, above=2pt] at (X1) {$x_{k+1}$};
  \node[cTrue, right=2pt] at (X2) {$x_{k+2}$};

  % radius
  \draw[<->, black!70] (Z0) -- ++(180:\R) node[pos=0.55, above, font=\footnotesize] {$\delta_{\max}$};

  % ---------------- time axis ----------------
  \draw[->, black!70] (-1.7,\yax) -- (16.4,\yax) node[below left] {time};
  \foreach \Z/\t in {Z0/k, Z1/k+1, Z2/k+2}{
    \path (\Z) ++(0,-\R) coordinate (B);
    \draw[black!25, dashed] (B) -- (B |- 0,\yax);
    \draw[black!70] ($(B |- 0,\yax)+(0,0.08)$) -- ++(0,-0.16) node[below] {$\t$};
  }

  % ---------------- legend ----------------
  \begin{scope}[shift={(-1.6,-2.65)}, font=\footnotesize]
    \node[nom] at (0,0) {};            \node[right] at (0.1,0) {nominal initial state};
    \node[pred] at (4.1,0) {};         \node[right] at (4.2,0) {predicted nominal state};
    \node[tru] at (8.4,0) {};          \node[right] at (8.5,0) {true state};
    \draw[fb] (11.1,0) -- (11.6,0);    \node[right] at (11.6,0) {tail $\gamma^{\mathrm{tail}}_k$};
    \draw[tube] (0,-0.42) circle (0.15);  \node[right] at (0.2,-0.42) {tube $\mathbb{T}_k$, see \eqref{eqn:tube_parameterized}};
    \draw[init] (4.0,-0.42) -- (4.55,-0.42); \node[right] at (4.55,-0.42) {initialization curve $\gamma^{\mathrm{init}}_k\in\mathcal{A}_k$};
    \draw[flownom] (10.3,-0.42) -- (10.85,-0.42); \node[right] at (10.85,-0.42) {nominal model};
    \draw[flowtrue] (13.35,-0.42) -- (13.9,-0.42); \node[right] at (13.9,-0.42) {true system};
  \end{scope}
\end{tikzpicture}%
  \else\fbox{\parbox{0.9\linewidth}{\centering\vspace{1cm}TikZ figure \texttt{\detokenize{figures/tube_illustration}} (hidden for fast compile)\vspace{1cm}}}%
  \fi}
\caption{Illustration of RCCM-based tube MPC\rv{. The} nominal initial state is selected on the initialization curve, and the true state remains in the tube.}
\label{fig:tube_illustration}
\end{figure*}
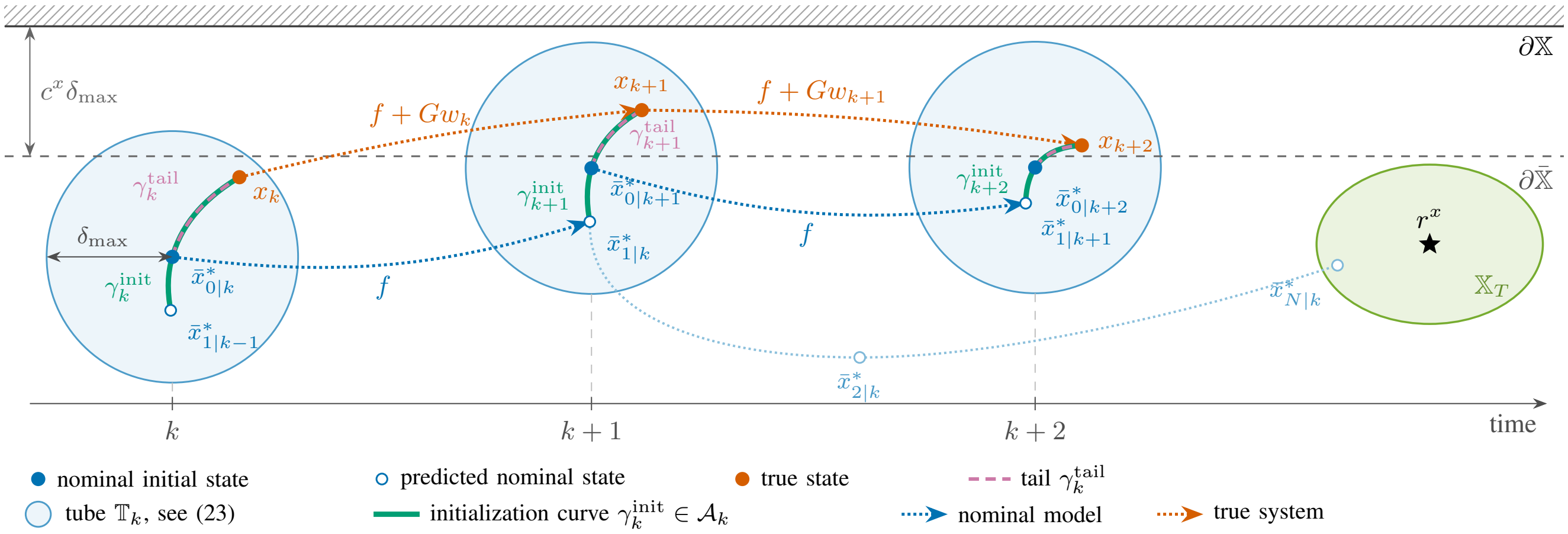

\subsection{MPC Problem and Admissible Curves}   
The tightened state \rv{and input constraint sets and the terminal set} are defined as
\begin{subequations}
\begin{align}
\bar{\mathbb{X}}
&:= \left\{
x\in\mathbb{R}^{n_x}
\mid
h^x(x) + c^x\delta_{\text{max}}\leq 0
\right\}, \label{eqn:const_tightented_state}\\
\bar{\mathbb{U}}
&:= \left\{
u\in\mathbb{R}^{n_u}
\mid
h^u(u)+ c^u\delta_{\text{max}}\leq 0
\right\}, \label{eqn:const_tightented_input}
\\
\mathbb{X}_T
&:= \left\{
x\in\mathbb{R}^{n_x}
\mid
h_N(x)\leq 0
\right\},
\end{align}    
\end{subequations}
where $h_N:\mathbb{R}^{n_x}\to\mathbb{R}^{N_T}$, $N_T\in\mathbb{N}_{\geq 1}$, is continuous, $c^x$ and $c^u$ are defined as in Remark~\ref{rem:constraint_prop}, and $\delta_{\max}$ is the worst-case tube size~\eqref{eqn:tightening_constant}. Since $c^x,c^u>0$ and $\delta_{\max}\ge0$, $\bar{\mathbb{X}}\subseteq\mathbb{X}$ and $\bar{\mathbb{U}}\subseteq\mathbb{U}$.

\begin{problem}\label{Prob:robust_MPC}
Given the reference $r^x\in\mathbb{R}^{n_x}$ and $r^u\in\mathbb{R}^{n_u}$ satisfying Assumption~\ref{assm:reference}, the RCCM-based tracking MPC problem at time $k$ is
\begin{subequations}\label{eqn:prob2}
\begin{align}
\min_{\bar{x}_{0|k},\,\bar{\mathbf{u}}_k,\eta_k} &  \ell_N(\bar{x}_{N|k},r^x) + \sum_{i=0}^{N-1} \ell(\bar{x}_{i|k},\bar{u}_{i|k},r^x,r^u) \nonumber \\
\text{s.t.}\quad
& \bar{x}_{i+1|k} = f(\bar{x}_{i|k},\bar{u}_{i|k}),
  \quad i\in\mathbb{I}_{[0,N-1]}, \label{eqn:prob2_c1}\\
& h^u(\bar{u}_{i|k}) + c^u\delta_{\max} \leq 0,
  \quad i\in\mathbb{I}_{[0,N-1]}, \label{eqn:prob2_c3}\\
& h^x(\bar{x}_{i|k}) + c^x\delta_{\max} \leq 0,
  \quad i\in\mathbb{I}_{[0,N-1]}, \label{eqn:prob2_c4}\\
      & \gamma^{\mathrm{init}}_k(\eta_k) = \bar{x}_{0|k}, \quad \eta_k\in[0,1],\label{eqn:prob2_c6}\\
& h_N(\bar{x}_{N|k}) \leq 0. \label{eqn:prob2_c5}
\end{align}
\end{subequations}
\end{problem}
Here, the \rv{nominal initial state} $\bar{x}_{0|k}$ is an optimization variable and the predicted input \rv{sequence is denoted by} $\bar{\mathbf{u}}_{k} := \mathrm{col}(\bar u_{0|k},\dots,\bar u_{N-1|k})$.
The notation $a_{i|k}$, for a variable $a$, denotes the predicted value of $a_{k+i}$ at time instant $k$. Further, $N\in\mathbb{N}_{\geq 1}$ is the prediction horizon, and $\bar{x}^*_{i|k}$, $\bar{u}^*_{i|k}$ denote the solution of Problem~\ref{Prob:robust_MPC} that is applied at time $k$\rv{, which is an optimal solution unless stated otherwise}.

To guarantee recursive feasibility and asymptotic stability of the nominal
MPC scheme, we impose the following standard assumptions on the stage and
terminal costs, the tightened constraint sets, and the terminal ingredients,
\rv{see}~\cite[Ch.~2]{bookRawlings2017}.

\begin{assumption}\label{assm:stability_1}
    The functions $\ell:\mathbb{X}\times \mathbb{U}\times \mathbb{X}\times \mathbb{U}\rightarrow \mathbb{R}_{\geq 0}$ and $\ell_N:\mathbb{X}_T\times \mathbb{X}_T \rightarrow\mathbb{R}_{\geq 0}$ are continuous and satisfy $\ell(r^x,r^u,r^x,r^u) = 0$ and $\ell_N(r^x,r^x) = 0$.
\end{assumption}

\begin{assumption}\label{assm:mpc_constraints}
    The sets $\bar{\mathbb{X}}$, $\bar{\mathbb{U}}$ and $\mathbb{X}_T\subseteq \bar{\mathbb{X}}$ are compact. Furthermore, it holds that $r^x\in \bar{\mathbb{X}}$, $r^u\in \bar{\mathbb{U}}$ and $r^x \in\operatorname{int}(\mathbb{X}_T)$, where $\operatorname{int}(\cdot)$ denotes the interior of a set.
\end{assumption}

\begin{assumption}\label{assm:stability_3}
% REMOVED: unused definition of the set of feasible states X_N (it also referred to \eqref of a problem environment).
\rv{The functions $\ell$, $\ell_N$ and the set $\mathbb{X}_T$} have the following properties\rv{.}
    \begin{itemize}
        \item[($i$)] there exists a terminal control law $\bar{\kappa}(\cdot,r^x,r^u):\mathbb{X}_T\to\mathbb{R}^{n_u}$ such that, for all $x\in\mathbb{X}_T$, the input $u=\bar{\kappa}(x,r^x,r^u)$ satisfies $(x,u)\in \bar{\mathbb{X}} \times \bar{\mathbb{U}}$ and
        \begin{align*}
            & f(x,u) \in \mathbb{X}_T, \\
            & \ell_N(f(x,u),r^x) - \ell_N(x,r^x) \leq - \ell(x,u,r^x,r^u), 
        \end{align*}
        \item[($ii$)] there exist $\lambda_1,\lambda_T\in\mathcal{K}_{\infty}$ satisfying 
        \begin{align*}
                \ell(x,u,r^x,r^u)
        &\geq \lambda_1(\|x-r^x\|), \quad
        \forall (x,u) \in \mathbb{X} \times \mathbb{U}, \\
        \ell_N(x,r^x)
        &\leq \lambda_T(\|x-r^x\|), \quad
        \forall x\in\mathbb{X}_T. 
        \end{align*}
            \end{itemize}
\end{assumption}

The working principle of the proposed controller is depicted in Fig.~\ref{fig:tube_illustration}. At each time instant $k$, Problem~\ref{Prob:robust_MPC} is solved for the measured state $x_k$ of the true system~\eqref{eqn:sys}, which yields the optimal nominal initial state $\bar{x}^*_{0|k}$ and the first nominal input $\bar{u}^*_{0|k}$. The true state is kept within the tube
\begin{equation}\label{eqn:tube_parameterized}
\mathbb{T}_k:=\big\{x\in\mathbb{R}^{n_x}\;\big|\;\exists\,c\in\Gamma(\bar x^*_{0|k},x)\ \text{with}\
E(c)\le\delta_{\max}^2\big\}
\end{equation}
for $k\in\mathbb{N}$, \rv{which is} the set of states that can be reached from the nominal initial state by a curve of energy at most $\delta^2_{\max}$.

As in tube MPC with an optimized nominal initial state~\cite{mayne2005robust}, and similar to the interpolated initial state in stochastic MPC~\cite{kohler2022recursively,schluter2022stochastic} and Koopman-based MPC~\cite{deJong2024Koopman}, the nominal initial state $\bar{x}_{0|k}$ is not fixed to the measured state $x_k$, which is key to achieving recursive feasibility. Instead, by~\eqref{eqn:prob2_c6}, it can be selected anywhere along an initialization curve $\gamma^{\mathrm{init}}_k$ from the previously predicted state $\bar{x}^*_{1|k-1}=\gamma^{\mathrm{init}}_k(0)$ to the measured state $x_k=\gamma^{\mathrm{init}}_k(1)$\rv{. The choice $\eta_k=0$ keeps the previously predicted nominal trajectory, whereas $\eta_k=1$ resets the nominal state to the measured state.} This curve must be admissible in the sense of the following definition.

\begin{definition}\label{def:curves}
\nb{For $k\in\mathbb{N}_{\geq1}$, let $\gamma^{\mathrm{p}}_k\in \Gamma(\bar x^*_{1|k-1},x_k)$ denote the propagated
curve~\eqref{eqn:propagated_curve} of the feedback curve $\gamma_{k-1}$ in Theorem~\ref{thrm:robust_contraction}, applied at time $k-1$. The set
of \emph{admissible initialization curves} is
\begin{equation}\label{eqn:admissible}
\mathcal{A}_k:=\big\{c\in \Gamma(\bar x^*_{1|k-1},x_k) \;\big|\; E(c)\le E(\gamma^{\mathrm{p}}_k)\big\},
\end{equation}
and the \emph{initialization curve} is any $\gamma^{\mathrm{init}}_k\in\mathcal{A}_k$.}
\end{definition}

\begin{remark}\label{rem:selections}
At $k=0$, no propagated curve exists. Instead, the initialization curve is selected as the
straight line $\gamma^{\mathrm{init}}_0(s):=\bar x_{0|0}+s\,(x_0-\bar x_{0|0})$,
and~\eqref{eqn:prob2_c6} is replaced by
$\|\bar x_{0|0}-x_0\|^2\le\delta_{\max}^2/\overline{m}$. The feedback curve is
then $\gamma_0:=\gamma^{\mathrm{init}}_0$ with $\bar x_{0|0}=\bar x^*_{0|0}$. If $x_0\in\mathbb{X}$, this straight line lies in $\operatorname{conv}(\mathbb{X})\rv{\subseteq\mathbb{X}_{\mathrm M}}$, since
$\bar x^*_{0|0}\in\bar{\mathbb{X}}\subseteq\mathbb{X}$,
so~\eqref{eq:metric_upper} gives
$E(\gamma_0)\le\overline{m}\,\|x_0-\bar x^*_{0|0}\|^2\le\delta_{\max}^2$. Hence, this choice satisfies the condition $E(\gamma_0) \le \delta_{\max}^2$ in Theorems~\ref{thm:constraint_satisfaction} and \ref{thm:ISS}. Any other choice with this property can be used as well. For $k\in\mathbb{N}_{\geq1}$, examples of curves in $\mathcal{A}_k$ are \rv{as follows.}
\begin{itemize}
    \item[(i)] a minimizing geodesic segment, if one exists;
    \item[(ii)] the propagated curve $\gamma^{\mathrm{p}}_k$ itself, which requires no optimization;
    \item[(iii)] any curve with lower energy than $\gamma^{\mathrm{p}}_k$, \rv{for instance} obtained by a descent method warm-started at $\gamma^{\mathrm{p}}_k$\rv{,} provided the curve remains in $\mathbb{X}_{\mathrm M}$.
\end{itemize}
\end{remark}

Let $\eta^*_k$ be the value of $\eta_k$ in the solution of Problem~\ref{Prob:robust_MPC} applied at time $k$, such that $\bar x^*_{0|k}=\gamma^{\mathrm{init}}_k(\eta^*_k)$. For
$k\in\mathbb{N}_{\geq1}$, the part of $\gamma^{\mathrm{init}}_k$ from
$\bar x^*_{0|k}$ to $x_k$ is the \emph{tail}
\begin{equation}\label{eqn:tail}
\gamma^{\mathrm{tail}}_k(s):=\gamma^{\mathrm{init}}_k\big(\eta^*_k+s\,(1-\eta^*_k)\big),
\quad s\in[0,1].
\end{equation}
The feedback curve $\gamma_k\in\Gamma(\bar x^*_{0|k},x_k)$ is any curve with no more energy than the tail. For $k=0$, the initialization of Remark~\ref{rem:selections} is used. The feedback curve, its input curve and the applied input satisfy
\begin{subequations}\label{eqn:feedback_law}
\begin{align}
E(\gamma_k)&\le E(\gamma^{\mathrm{tail}}_k),\quad k\in\mathbb{N}_{\geq1},
\label{eqn:feedback_curve}\\
\gamma^u_k(s)&:=\bar u^*_{0|k}+\int_0^s K\big(\gamma_k(\tau)\big)\,
\gamma_k'(\tau)\,d\tau,\label{eqn:feedback_input}\\
u_k&:=\gamma^u_k(1).\label{eqn:mpc_input}
\end{align}
\end{subequations}
The closed-loop system is given by~\eqref{eqn:sys} and~\eqref{eqn:mpc_input}.

\subsection{Closed-Loop Guarantees}
We first show recursive feasibility and then use it to prove robust constraint
satisfaction and input-to-state stability. 

\begin{theorem}
\label{thrm:recursive_feasibility}
Suppose Assumptions~\ref{assm:mpc_constraints} and \ref{assm:stability_3} hold and that Problem~\ref{Prob:robust_MPC} is feasible at time instant $k$, and let a feasible (not necessarily optimal) solution $\bar{x}^*_{i|k}$, $\bar{u}^*_{i|k}$ be applied at time $k$. Then, Problem~\ref{Prob:robust_MPC} is feasible at time instant $k+1$ for any initialization curve $\gamma^{\mathrm{init}}_{k+1}\in\mathcal{A}_{k+1}$. Consequently, if Problem~\ref{Prob:robust_MPC} is feasible at $k=0$ and such an initialization curve is used at every $k\in\mathbb{N}_{\geq1}$, it is feasible for all $k\in\mathbb{N}$.
\end{theorem}
\begin{proof}
Consider the candidate solution at time instant $k+1$ obtained by shifting the feasible solution applied at time $k$ and appending the terminal control law of Assumption~\ref{assm:stability_3}(i)\rv{, given by}
\begin{align*}
\bar{x}_{0|k+1}&:=\bar{x}^*_{1|k},\qquad \bar{x}_{i|k+1}:=\bar{x}^*_{i+1|k},\quad i=1,\dots,N-1,\\
\bar{u}_{i|k+1}&:=\bar{u}^*_{i+1|k},\quad i=0,\dots,N-2,\\
\bar{u}_{N-1|k+1}&:=\bar{\kappa}(\bar{x}^*_{N|k},r^x,r^u),\;
\bar{x}_{N|k+1}:=f\big(\bar{x}^*_{N|k},\bar{u}_{N-1|k+1}\big).
\end{align*}
The dynamics constraints hold by construction. The tightened constraints hold for $\bar{x}_{i|k+1}$ and for $\bar{u}_{i|k+1}$, $i=0,\dots,N-2$, since they are feasible at time $k$\rv{, and for} $\bar{x}_{N-1|k+1}=\bar{x}^*_{N|k}\in\mathbb{X}_T\subseteq\bar{\mathbb{X}}$\rv{. Constraint~\eqref{eqn:prob2_c6} holds with $\eta_{k+1}=0$, since} $\bar{x}_{0|k+1}=\bar{x}^*_{1|k} = \gamma^{\mathrm{init}}_{k+1}(0)$. Since $\bar{x}^*_{N|k}\in\mathbb{X}_T$, Assumption~\ref{assm:stability_3}(i) gives $\bar{u}_{N-1|k+1}\in\bar{\mathbb{U}}$ and $\bar{x}_{N|k+1}\in\mathbb{X}_T\subseteq\bar{\mathbb{X}}$, where the inclusion follows from Assumption~\ref{assm:mpc_constraints}. Hence, the candidate is feasible at time $k+1$. The last claim follows by induction.
\end{proof}

\begin{theorem}\label{thm:constraint_satisfaction}
Suppose that Assumptions~\ref{assm:model_differentiability}, \ref{assm:constraint_sets}, \ref{assm:metric_bounds}, \ref{assumption:1}, \ref{assm:mpc_constraints}
and \ref{assm:stability_3} hold and that Problem~\ref{Prob:robust_MPC} is feasible at $k=0$. At
each $k\in\mathbb{N}$, let a feasible (not necessarily optimal) solution $\bar{x}^*_{i|k}$,
$\bar{u}^*_{i|k}$ be applied, \rv{that is,} $u_k=\kappa(\bar{x}^*_{0|k},x_k,\bar{u}^*_{0|k})$, with $\kappa$
evaluated along a feedback curve $\gamma_k\in\Gamma(\bar{x}^*_{0|k},x_k)$, where $E(\gamma_0)\leq\delta^2_{\max}$ and, for $k\in\mathbb{N}_{\ge1}$, $\gamma_k$ satisfies
\eqref{eqn:feedback_curve} with $\bar x^*_{0|k}=\gamma^{\mathrm{init}}_k(\eta^*_k)$ and
$\gamma^{\mathrm{init}}_k$ admissible, see Definition~\ref{def:curves}. Then the true closed-loop
state and input generated by \eqref{eqn:sys} and \eqref{eqn:mpc_input} satisfy
$(x_k,u_k)\in\mathbb{X}\times\mathbb{U}$ and
\begin{align*}
d(\bar{x}^*_{0|k},x_k)\leq L(\gamma_{k})
\leq \sqrt{E(\gamma_{k})}\leq\delta_{\max}
\end{align*}
for all $k\in\mathbb{N}$.
\end{theorem}

\begin{proof}
\rv{Let $L_k:=L(\gamma_{k})$ and $E_k:=E(\gamma_{k})$. We show by induction that
Problem~\ref{Prob:robust_MPC} is feasible and $E_k\leq\delta^2_{\max}$ for
all $k\in\mathbb{N}$, and that this implies $(x_k,u_k)\in\mathbb{X}\times\mathbb{U}$.

At $k=0$, both hold by assumption. Next, suppose that both hold for some
$k\in\mathbb{N}$, so that $\bar{x}^*_{0|k}\in\bar{\mathbb{X}}$ and $\bar{u}^*_{0|k}\in\bar{\mathbb{U}}$. Then} $L_k\leq \sqrt{E_k}\leq\delta_{\max}$ by \eqref{eqn:length_energy_bound}. Since
$c^x,c^u> 0$, $\bar{x}^*_{0|k}\in\bar{\mathbb{X}}$ and $\bar{u}^*_{0|k}\in\bar{\mathbb{U}}$,
\begin{align*}
   & h^x(\bar{x}^*_{0|k})+c^x L_k\leq h^x(\bar{x}^*_{0|k})+c^x\delta_{\max}\leq 0, \\
   & h^u(\bar{u}^*_{0|k})+c^u L_k\leq h^u(\bar{u}^*_{0|k})+c^u \delta_{\max}\leq 0 .
\end{align*}
Hence, Proposition~\ref{prop:Constraint_satisfaction} with $z=\bar{x}^*_{0|k}$, $x=x_k$,
$v=\bar{u}^*_{0|k}$ and $\gamma=\gamma_{k}$ gives
$(\gamma_{k}(s),\gamma^u_{k}(s))\in\mathbb{X}\times\mathbb{U}$ for all $s\in[0,1]$, where
$\gamma^u_{k}$ is the input curve \eqref{eqn:feedback_1}. In particular, $x_k=\gamma_{k}(1)\in\mathbb{X}$
and $u_k=\gamma^u_{k}(1)\in\mathbb{U}$.

By the previous step, Theorem~\ref{thrm:robust_contraction} applies with
$\bar x_k=\bar x^*_{0|k}$ and $\bar u_k=\bar u^*_{0|k}$. Since
$f(\bar x^*_{0|k},\bar u^*_{0|k})=\bar x^*_{1|k}$ by \eqref{eqn:prob2_c1}, the propagated curve
satisfies $\gamma^{\mathrm{p}}_{k+1}\in\Gamma(\bar x^*_{1|k},x_{k+1})$, and
\begin{align}\label{eqn:proof_energy}
\begin{split}
E(\gamma^{\mathrm{init}}_{k+1}) 
&\overset{\eqref{eqn:admissible}}{\leq} E(\gamma^{\mathrm{p}}_{k+1}) \\
&\overset{\eqref{eqn:robust_property}}{\leq}(1-\alpha)E_k+  w_k^\top D\, w_k\\
&\overset{\eqref{eqn:disturbance_bounds}}{\leq} (1-\alpha)\delta_{\max}^2 + b_w \overset{\eqref{eqn:tightening_constant}}{=} \delta_{\max}^2 .
\end{split}
\end{align}
\rv{Hence, $\mathcal{A}_{k+1}\neq\emptyset$, and Problem~\ref{Prob:robust_MPC} is feasible at $k+1$ by Theorem~\ref{thrm:recursive_feasibility}.}
It remains to show that $E(\gamma^{\mathrm{tail}}_{k+1})\leq E(\gamma^{\mathrm{init}}_{k+1})$, \rv{which means} that
the tail $\gamma^{\mathrm{tail}}_{k+1}$, the part of $\gamma^{\mathrm{init}}_{k+1}$ from
$\bar x^*_{0|k+1}=\gamma^{\mathrm{init}}_{k+1}(\eta^*_{k+1})$ to $x_{k+1}$, has no larger energy than
$\gamma^{\mathrm{init}}_{k+1}$. If $\eta^*_{k+1}=1$, then $\gamma^{\mathrm{tail}}_{k+1}\equiv x_{k+1}$
and its energy is zero. Otherwise, let
$\phi(s):=\eta^*_{k+1}+s(1-\eta^*_{k+1})$ and
$\varepsilon(t):=\gamma^{\mathrm{init}\prime}_{k+1}(t)^\top M(\gamma^{\mathrm{init}}_{k+1}(t))\,\gamma^{\mathrm{init}\prime}_{k+1}(t)\geq0$.
Since $\gamma^{\mathrm{tail}\prime}_{k+1}(s)=(1-\eta^*_{k+1})\,\gamma^{\mathrm{init}\prime}_{k+1}(\phi(s))$ for all but finitely many
$s\in[0,1]$, the substitution $t=\phi(s)$ gives
\begin{align}
E(\gamma^{\mathrm{tail}}_{k+1})
&= \int_0^1 \gamma_{k+1}^{\mathrm{tail}\prime}(s)^\top M\big(\gamma_{k+1}^{\mathrm{tail}}(s)\big)\, \gamma_{k+1}^{\mathrm{tail}\prime}(s)\, ds \nonumber\\
& = (1-\eta^*_{k+1})^2\int_0^1 \varepsilon\big(\phi(s)\big)\, ds \nonumber\\
&= (1-\eta^*_{k+1})\int_{\eta^*_{k+1}}^1 \varepsilon(t)\, dt \nonumber\\
&\leq (1-\eta^*_{k+1})\,E(\gamma^{\mathrm{init}}_{k+1}) \label{eqn:tail_energy}\\
&\leq E(\gamma^{\mathrm{init}}_{k+1})
\overset{\eqref{eqn:proof_energy}}{\leq}\delta^2_{\max}, \nonumber
\end{align}
where the inequality uses $\varepsilon\geq0$ and $0<1-\eta^*_{k+1}\leq1$. Since $\gamma_{k+1}$
satisfies \eqref{eqn:feedback_curve}, it follows that
$E_{k+1}\leq E(\gamma^{\mathrm{tail}}_{k+1})\leq\delta^2_{\max}$.
This completes the induction, and hence $(x_k,u_k)\in\mathbb{X}\times\mathbb{U}$ for all
$k\in\mathbb{N}$. Finally, the claimed chain of inequalities follows from
$\gamma_{k}\in\Gamma(\bar x^*_{0|k},x_k)$, \eqref{eqn:length_energy_bound} and $E_k\leq\delta_{\max}^2$.
\end{proof}

Next, we show that the closed-loop system~\eqref{eqn:sys}, \eqref{eqn:mpc_input}
satisfies an \rv{ISS} estimate with respect to $r^x$, see~\cite{JIANG2001857,magni2006regional}, for all initial states for which Problem~\ref{Prob:robust_MPC} is feasible and $E(\gamma_0)\le\delta_{\max}^2$. To this end, let
\begin{equation*}
J_N(\xi,\bar{\mathbf{u}}):=\ell_N(\bar x_{N},r^x)
+\sum_{i=0}^{N-1}\ell(\bar x_{i},\bar u_{i},r^x,r^u),
\end{equation*}
with $\bar x_0=\xi$ and $\bar x_{i+1}=f(\bar x_i,\bar u_i)$, let $\mathcal{X}_N$ be the
set of all $\xi\in\mathbb{R}^{n_x}$ for which there exists $\bar{\mathbf u}$ such
that~\eqref{eqn:prob2_c1}--\eqref{eqn:prob2_c4} and~\eqref{eqn:prob2_c5} hold with
$\bar x_{0|k}=\xi$, and define the value function
\begin{equation}\label{eqn:value_func}
V_N(\xi):=\min_{\bar{\mathbf u}}\ J_N(\xi,\bar{\mathbf u})\quad
\text{s.t.~\eqref{eqn:prob2_c1}--\eqref{eqn:prob2_c4}, \eqref{eqn:prob2_c5}},
\quad \xi\in\mathcal{X}_N .
\end{equation}
Along the closed loop, we write $V_k:=V_N(\bar x^*_{0|k})$, which equals the optimal
cost of Problem~\ref{Prob:robust_MPC} at time $k$. \rv{The next lemma bounds the value function and its decrease along the closed loop.}

\begin{lemma}\label{lem:V_bounds}
Suppose that Assumptions~\ref{assm:model_differentiability}, \ref{assm:reference} and~\ref{assm:stability_1}--\ref{assm:stability_3} hold. Then $\mathbb{X}_T\subseteq\mathcal{X}_N$, $V_N$ is well defined on $\mathcal{X}_N$, and there exists $\lambda_V\in\mathcal{K}_\infty$ such that
\begin{equation}\label{eqn:V_bounds}
\lambda_1(\|\xi-r^x\|)\le V_N(\xi)\le\lambda_V(\|\xi-r^x\|),\qquad\forall\,\xi\in\mathcal{X}_N .
\end{equation}
Moreover, if Problem~\ref{Prob:robust_MPC} is feasible at $k=0$, the
initialization curves are as in Theorem~\ref{thrm:recursive_feasibility} and
an optimal solution is applied at each $k\in\mathbb{N}$, then
\begin{equation}\label{eqn:V_decrease}
V_{k+1}\le V_k-\lambda_1\big(\|\bar x^*_{0|k}-r^x\|\big),\qquad\forall k\in\mathbb{N}.
\end{equation}
\end{lemma}

\begin{proof}
With $\tilde x:=x-r^x$ and $\tilde u:=u-r^u$, and with constraint set $\bar{\mathbb{X}}\times\bar{\mathbb{U}}$, terminal set $\mathbb{X}_T$, stage cost $\ell(\cdot,\cdot,r^x,r^u)$ and terminal cost $\ell_N(\cdot,r^x)$, our assumptions become~\cite[Assumptions~2.2, 2.3, 2.14]{bookRawlings2017}. Hence, a minimizer in~\eqref{eqn:value_func} exists for every $\xi\in\mathcal{X}_N$ by~\cite[Prop.~2.4]{bookRawlings2017}, and $\mathbb{X}_T\subseteq\mathcal{X}_N$, since applying $\bar\kappa$ for $N$ steps is feasible for every $\xi\in\mathbb{X}_T$ by Assumption~\ref{assm:stability_3}(i). The lower bound in~\eqref{eqn:V_bounds} follows from $\ell,\ell_N\geq0$ (Assumption~\ref{assm:stability_1}) and Assumption~\ref{assm:stability_3}(ii), and the upper bound follows from~\cite[Prop.~2.16]{bookRawlings2017}, since $r^x\in\operatorname{int}(\mathbb{X}_T)$.

For~\eqref{eqn:V_decrease}, the candidate in the proof of Theorem~\ref{thrm:recursive_feasibility} is feasible at $k+1$ with $\eta_{k+1}=0$. By optimality, $V_{k+1}$ is upper bounded by the cost of this candidate. Hence, with $\bar u_N:=\bar\kappa(\bar x^*_{N|k},r^x,r^u)$,
\begin{align*}
V_{k+1}
&\le V_k-\ell(\bar x^*_{0|k},\bar u^*_{0|k},r^x,r^u)-\ell_N(\bar x^*_{N|k},r^x)\\
&\quad+\ell(\bar x^*_{N|k},\bar u_N,r^x,r^u)+\ell_N\big(f(\bar x^*_{N|k},\bar u_N),r^x\big)\\
&\le V_k-\lambda_1\big(\|\bar x^*_{0|k}-r^x\|\big),
\end{align*}
by Assumption~\ref{assm:stability_3}(i), (ii).
\end{proof}

\rv{The decrease~\eqref{eqn:V_decrease} holds for all disturbance realizations, since the shifted candidate with $\eta_{k+1}=0$ does not depend on the measured state. Hence, the nominal initial state converges to $r^x$ and the disturbance only affects the size of the tube. To prove ISS,} we additionally need the following assumption on the \rv{feedback curves}.

\begin{assumption}\label{assm:no_detour}
There exists $m_\gamma>0$ such that, along the closed loop, the feedback curves
satisfy
\begin{equation}\label{eqn:no_detour}
E(\gamma_k)\le m_\gamma\,\|\bar x^*_{0|k}-x_k\|^2,
\end{equation}
for all $k\in\mathbb{N}$ \nb{with $x_k\in\mathbb{X}$.}
\end{assumption}

Assumption~\ref{assm:no_detour} \rv{excludes feedback curves that take a detour between the nominal and the true state. It} holds with $m_\gamma=\overline m$ if $\gamma_k$ is
obtained by Algorithm~\ref{alg:online}. Next, we show that the distance between the nominal and the true state is bounded by the distance between the true state and the reference.

\begin{lemma}\label{lem:nominal_distance}
Suppose that Assumptions~\ref{assm:model_differentiability}, \ref{assm:reference} and~\ref{assm:stability_1}--\ref{assm:stability_3} hold. Let $k\in\mathbb{N}$, suppose that Problem~\ref{Prob:robust_MPC} is feasible at time $k$,
and let $\bar x^*_{0|k}$ be an optimal solution. Then there exist $\sigma_e,\sigma_x\in\mathcal{K}_\infty$, independent of $k$, such that
\begin{subequations}\label{eqn:nominal_distance}
\begin{align}
    \|\bar x^*_{0|k}-r^x\|&\le\sigma_e(\|x_k-r^x\|), \label{eqn:nominal_distance_a} \\
\|\bar x^*_{0|k}-x_k\|&\le\sigma_x(\|x_k-r^x\|). \label{eqn:nominal_distance_b}
\end{align}
\end{subequations}
\end{lemma}
\begin{proof}
By the triangle inequality, $\|\bar x^*_{0|k}-x_k\|\le \|x_k-r^x\|+\|\bar x^*_{0|k}-r^x\|$, so it suffices to bound $\|\bar x^*_{0|k}-r^x\|$ in terms of $\|x_k-r^x\|$. Since
$r^x\in\operatorname{int}(\mathbb{X}_T)$, there exists $\rho_T>0$ with
$\{\xi\mid\|\xi-r^x\|<\rho_T\}\subseteq\mathbb{X}_T$, and
$R_{\bar{\mathbb X}}:=\max_{\xi\in\bar{\mathbb{X}}}\|\xi-r^x\|<\infty$ since $\bar{\mathbb{X}}$ is compact
(Assumption~\ref{assm:mpc_constraints}).

Consider the case $x_k\in\mathbb{X}_T$. By Lemma~\ref{lem:V_bounds}, $\mathbb{X}_T\subseteq\mathcal{X}_N$, so $V_N(x_k)\le\lambda_V(\|x_k-r^x\|)$ by~\eqref{eqn:V_bounds}. Moreover,
$\bar x_{0|k}=x_k$ is feasible for Problem~\ref{Prob:robust_MPC}\rv{. This holds} for $k\ge1$ via
$\eta_k=1$, since $x_k=\gamma^{\mathrm{init}}_k(1)$, and for $k = 0$ since the initial-state constraint at $k = 0$ admits $\bar{x}_{0|0} = x_0$. By optimality and~\eqref{eqn:V_bounds}, $\lambda_1(\|\bar x^*_{0|k}-r^x\|)\le V_N(\bar x^*_{0|k})\le V_N(x_k)\le\lambda_V(\|x_k-r^x\|)$, \rv{and hence} $\|\bar x^*_{0|k}-r^x\|\le\lambda_1^{-1}(\lambda_V(\|x_k-r^x\|))$.

Consider the case $x_k\notin\mathbb{X}_T$. Then $\|x_k-r^x\|\ge\rho_T$, and since
$\bar x^*_{0|k}\in\bar{\mathbb{X}}$, it holds that $\|\bar x^*_{0|k}-r^x\|\le R_{\bar{\mathbb X}}\le R_{\bar{\mathbb X}}\|x_k-r^x\|/\rho_T$.

Hence,~\eqref{eqn:nominal_distance_a} holds with
$\sigma_e(\tau):=\max\{\lambda_1^{-1}(\lambda_V(\tau)),\,R_{\bar{\mathbb X}}\tau/\rho_T\}$, and, by the
triangle inequality above,~\eqref{eqn:nominal_distance_b} holds with
$\sigma_x(\tau):=\tau+\sigma_e(\tau)$. Both functions are of class $\mathcal{K}_\infty$.
\end{proof}

Together with Assumption~\ref{assm:no_detour}, Lemma~\ref{lem:nominal_distance}
bounds the tube energy at any time instant in terms of the true state only. This
allows us to establish ISS from any time instant.

\begin{theorem}\label{thm:ISS}
Suppose that the hypotheses of Theorem~\ref{thm:constraint_satisfaction} hold with an optimal solution applied at each $k$, and that Assumptions~\ref{assm:reference}, \ref{assm:metric_bounds}, \ref{assm:stability_1} and \ref{assm:no_detour} hold. Then there exists $\beta\in\mathcal{KL}$ such that,
for all disturbance sequences with $w_k\in\mathbb{W}$ and all $l,k\in\mathbb{N}$ with
$k\ge l$, the closed-loop system~\eqref{eqn:sys}, \eqref{eqn:mpc_input} satisfies
\begin{equation}\label{eqn:ISS_bound}
\|x_k-r^x\|\le\beta\big(\|x_l-r^x\|,k-l\big)
+\frac{1}{\sqrt{\underline m\,\alpha}}\,\|D^{1/2}\mathbf{w}_{[l,k-1]}\|_\infty.
\end{equation}
\end{theorem}

\begin{proof}
\rv{By Theorem~\ref{thm:constraint_satisfaction}, Problem~\ref{Prob:robust_MPC} is feasible for all $k\in\mathbb{N}$.} Let $E_k:=E(\gamma_k)$.

We first bound the distance between the nominal initial state and the reference. Let $l\in\mathbb{N}$.
By~\eqref{eqn:V_bounds}, $\|\bar x^*_{0|k}-r^x\|\ge\lambda_V^{-1}(V_k)$, so~\eqref{eqn:V_decrease} gives
$V_{k+1}\le V_k-\lambda_1\circ\lambda_V^{-1}(V_k)$ for all $k\ge l$. By the
comparison lemma~\cite[Lemma~4.3]{JIANG200249}, applied from time $l$, there exists
$\beta_V\in\mathcal{KL}$ with $V_k\le\beta_V(V_l,k-l)$ for all $k\ge l$. To bound $V_l$, note that
$V_l\le\lambda_V(\|\bar x^*_{0|l}-r^x\|)\le\lambda_V(\sigma_e(\|x_l-r^x\|))$
by~\eqref{eqn:V_bounds} and~\eqref{eqn:nominal_distance_a}. Hence, by~\eqref{eqn:V_bounds},
\begin{align*}
\|\bar x^*_{0|k}-r^x\|&\le\lambda_1^{-1}\big(\beta_V(\lambda_V(\sigma_e(\|x_l-r^x\|)),k-l)\big)\\
&=:\beta_1(\|x_l-r^x\|,k-l),
\end{align*}
with $\beta_1\in\mathcal{KL}$.

Next, we bound the energy of the feedback curves, which determines the size of the tube. The first two inequalities in~\eqref{eqn:proof_energy} and the
last step of the proof of Theorem~\ref{thm:constraint_satisfaction} give
$E_{k+1}\le(1-\alpha)E_k+w_k^\top Dw_k
=(1-\alpha)E_k+\|D^{1/2}w_k\|^2$. Iterating from $l$ to $k$ gives
\begin{align*}
E_k&\le(1-\alpha)^{k-l}E_l+\sum_{j=l}^{k-1}(1-\alpha)^{k-1-j}\|D^{1/2}w_j\|^2\\
&\le(1-\alpha)^{k-l}E_l+\frac{1}{\alpha}\,\|D^{1/2}\mathbf{w}_{[l,k-1]}\|_\infty^2,
\end{align*}
where the last sum is bounded by a geometric series equal to $1/\alpha$. This yields
\begin{equation*}
\sqrt{E_k}\le(1-\alpha)^{\frac{k-l}{2}}\sqrt{E_l}
+\sqrt{1/\alpha}\,\|D^{1/2}\mathbf{w}_{[l,k-1]}\|_\infty.
\end{equation*}
\nb{Moreover, since $x_l\in\mathbb{X}$ by Theorem~\ref{thm:constraint_satisfaction}, Assumption~\ref{assm:no_detour} and~\eqref{eqn:nominal_distance_b} give
\begin{equation*}
\sqrt{E_l}\le\sqrt{m_\gamma}\,\|\bar x^*_{0|l}-x_l\|\le\sqrt{m_\gamma}\,\sigma_x(\|x_l-r^x\|).
\end{equation*}}

Finally, we combine both bounds. By the proof of Theorem~\ref{thm:constraint_satisfaction},
$\gamma_k(s)\in\mathbb{X}$ for all $s\in[0,1]$. Hence, by
\eqref{eq:metric_bounds} and the Cauchy--Schwarz inequality,
\begin{align*}
E_k &= \int_0^1 \gamma_k'(s)^\top M(\gamma_k(s))\,\gamma_k'(s)\,ds
\ \ge\ \underline{m}\int_0^1 \|\gamma_k'(s)\|^2\,ds \\
&\ge \underline{m}\Big(\int_0^1 \|\gamma_k'(s)\|\,ds\Big)^2
\ \ge\ \underline{m}\,\|x_k-\bar x^*_{0|k}\|^2,
\end{align*}
\rv{that is,} $\sqrt{\underline{m}}\,\|x_k-\bar x^*_{0|k}\|\le\sqrt{E_k}$.
With the triangle inequality and the bounds above,
\begin{align*}
\|x_k-r^x\|&\le \|\bar x^*_{0|k}-r^x\|+\tfrac{1}{\sqrt{\underline m}}\sqrt{E_k}\\
&\le\beta(\|x_l-r^x\|,k-l)
+\frac{1}{\sqrt{\underline m\,\alpha}}\,\|D^{1/2}\mathbf{w}_{[l,k-1]}\|_\infty,
\end{align*}
which is~\eqref{eqn:ISS_bound} with
\begin{equation*}
\beta(\tau,n):=\beta_1(\tau,n)
+\sqrt{m_\gamma/\underline m}\,(1-\alpha)^{n/2}\sigma_x(\tau).
\end{equation*}
Here, $\beta\in\mathcal{KL}$, since $\beta_1\in\mathcal{KL}$,
$\sigma_x\in\mathcal{K}_\infty$ and $(1-\alpha)^{n/2}$ decreases to zero.
\end{proof}

\begin{remark}\label{rem:suboptimal}
Recursive feasibility and constraint satisfaction hold for any feasible solution of
Problem~\ref{Prob:robust_MPC}, whereas optimality is used for ISS in
Lemmas~\ref{lem:V_bounds} and~\ref{lem:nominal_distance}. Extending ISS to suboptimal
solutions, \rv{for instance} warm-started at the shifted candidate as in~\cite{scokaert1999suboptimal},
requires additional cost conditions and is left for future research.
\end{remark}

\subsection{Homothetic Tube}
Next, we present a homothetic tube version of Problem~\ref{Prob:robust_MPC}, in the spirit of~\cite{sasfi2023robust}. Instead of tightening the constraints with the fixed tube size $\delta_{\max}$, the tube size $\delta_{i|k}$ is a decision variable\rv{. It is initialized with the energy bound~\eqref{eqn:tail_energy} of the tail and propagated along the horizon with the worst-case energy recursion. Hence, the tightening is small whenever the measured state is close to the predicted state.}
\begin{problem}\label{Prob:robust_MPC_homothetic}
Given the reference $r^x\in\mathbb{R}^{n_x}$ and $r^u\in\mathbb{R}^{n_u}$ satisfying Assumption~\ref{assm:reference}, the RCCM-based homothetic tube MPC problem at time $k\in\mathbb{N}_{\geq 1}$ is
\begin{subequations}\label{eqn:probh}
\begin{align}
&\min_{\substack{\bar{x}_{0|k},\,\bar{\mathbf{u}}_k,\\ \eta_k,\,\boldsymbol{\delta}_k}} \;
\ell_N(\bar{x}_{N|k},r^x) + \sum_{i=0}^{N-1} \ell(\bar{x}_{i|k},\bar{u}_{i|k},r^x,r^u) \nonumber \\
&\;\;\text{s.t.}\;\; \bar{x}_{i+1|k} = f(\bar{x}_{i|k},\bar{u}_{i|k}),\quad i\in\mathbb{I}_{[0,N-1]}, \label{eqn:probh_c1}\\
&\hphantom{\;\;\text{s.t.}\;\;} h^u(\bar{u}_{i|k}) + c^u\delta_{i|k} \leq 0,\quad i\in\mathbb{I}_{[0,N-1]}, \label{eqn:probh_c3}\\
&\hphantom{\;\;\text{s.t.}\;\;} h^x(\bar{x}_{i|k}) + c^x\delta_{i|k} \leq 0,\quad i\in\mathbb{I}_{[0,N-1]}, \label{eqn:probh_c4}\\
&\hphantom{\;\;\text{s.t.}\;\;} \delta_{i+1|k}^2 = (1-\alpha)\delta_{i|k}^2 + b_w, \quad i\in\mathbb{I}_{[0,N-2]}, \label{eqn:probh_grow}\\
&\hphantom{\;\;\text{s.t.}\;\;} \delta_{0|k}^2 = (1-\eta_k)\,E(\gamma^{\mathrm{init}}_k), \label{eqn:probh_d0}\\
&\hphantom{\;\;\text{s.t.}\;\;} \gamma^{\mathrm{init}}_k(\eta_k) = \bar{x}_{0|k}, \quad \eta_k\in[0,1], \label{eqn:probh_c6}\\
&\hphantom{\;\;\text{s.t.}\;\;} h_N(\bar{x}_{N|k}) \leq 0, \label{eqn:probh_c5}
\end{align}
\end{subequations}
with $\boldsymbol{\delta}_k := \col(\delta_{0|k},\dots,\delta_{N-1|k})\geq 0$. At $k=0$, \eqref{eqn:probh_d0} and~\eqref{eqn:probh_c6} are replaced by
\begin{equation}\label{eqn:probh_k0}
\delta_{0|0}^2 = \overline{m}\,\|\bar{x}_{0|0}-x_0\|^2 \leq \delta_{\max}^2 .
\end{equation}
\end{problem}
At $k=0$, \eqref{eqn:probh_k0} bounds the energy of the straight line from $\bar x_{0|0}$ to $x_0$, which lies in $\operatorname{conv}(\mathbb{X})$.

\begin{corollary}\label{cor:homothetic}
Suppose that the hypotheses of Theorem~\ref{thm:constraint_satisfaction} hold with Problem~\ref{Prob:robust_MPC} replaced by Problem~\ref{Prob:robust_MPC_homothetic} and with $E(\gamma_0)\le\delta^{*2}_{0|0}$. Then, for all $k\in\mathbb{N}$, Problem~\ref{Prob:robust_MPC_homothetic} is feasible, $\sqrt{E(\gamma_k)}\le\delta^*_{0|k}$, $\delta^*_{i|k}\le\delta_{\max}$ for $i\in\mathbb{I}_{[0,N-1]}$, and $(x_k,u_k)\in\mathbb{X}\times\mathbb{U}$. If, in addition, the hypotheses of Theorem~\ref{thm:ISS} hold, then the closed loop satisfies the ISS estimate~\eqref{eqn:ISS_bound}.
\end{corollary}
\begin{proof}
Let $\psi(\sigma):=(1-\alpha)\sigma+b_w$. By~\eqref{eqn:tightening_constant}, $\psi(\sigma)=\delta_{\max}^2-(1-\alpha)(\delta_{\max}^2-\sigma)$, so $\psi$ is increasing and $\psi(\sigma)\le\delta_{\max}^2$ if $\sigma\le\delta_{\max}^2$. Hence, by~\eqref{eqn:probh_grow}, $\delta_{0|k}\le\delta_{\max}$ implies $\delta_{i|k}\le\delta_{\max}$ for all $i\in\mathbb{I}_{[0,N-1]}$.

We show by induction that Problem~\ref{Prob:robust_MPC_homothetic} is feasible at each $k$ and that $E(\gamma_k)\le\delta^{*2}_{0|k}\le\delta_{\max}^2$. At $k=0$, this holds by assumption and~\eqref{eqn:probh_k0}. Suppose it holds at $k$. Then $L(\gamma_k)\le\delta^*_{0|k}$ by~\eqref{eqn:length_energy_bound}, and~\eqref{eqn:probh_c3}, \eqref{eqn:probh_c4} at $i=0$ and Proposition~\ref{prop:Constraint_satisfaction} give $(\gamma_k(s),\gamma^u_k(s))\in\mathbb{X}\times\mathbb{U}$ for all $s\in[0,1]$, in particular $(x_k,u_k)\in\mathbb{X}\times\mathbb{U}$. As in~\eqref{eqn:proof_energy},
\begin{equation}\label{eqn:homothetic_init}
E(\gamma^{\mathrm{init}}_{k+1})\le(1-\alpha)E(\gamma_k)+b_w
\le\psi(\delta^{*2}_{0|k})=\delta^{*2}_{1|k}.
\end{equation}
Take the candidate of the proof of Theorem~\ref{thrm:recursive_feasibility} with $\eta_{k+1}=0$, $\delta^2_{0|k+1}:=E(\gamma^{\mathrm{init}}_{k+1})$ and $\delta^2_{i+1|k+1}:=\psi(\delta^2_{i|k+1})$. Then~\eqref{eqn:probh_c1} and~\eqref{eqn:probh_grow}--\eqref{eqn:probh_c5} hold as in that proof. By~\eqref{eqn:homothetic_init}, $\delta^2_{0|k+1}\le\delta^{*2}_{1|k}$. By~\eqref{eqn:probh_grow}, both tubes are propagated by $\psi$, \rv{that is,} $\delta^2_{i+1|k+1}=\psi(\delta^2_{i|k+1})$ and $\delta^{*2}_{i+2|k}=\psi(\delta^{*2}_{i+1|k})$. Since $\psi$ is increasing, induction over $i$ gives $\delta_{i|k+1}\le\delta^*_{i+1|k}$, $i\in\mathbb{I}_{[0,N-2]}$. Hence, \eqref{eqn:probh_c3}, \eqref{eqn:probh_c4} hold for these $i$, since $(\bar x_{i|k+1},\bar u_{i|k+1})=(\bar x^*_{i+1|k},\bar u^*_{i+1|k})$ satisfies them at time $k$ with the larger tube $\delta^*_{i+1|k}$ and $c^x,c^u>0$. For $i=N-1$, they hold since $\bar x_{N-1|k+1}=\bar x^*_{N|k}\in\mathbb{X}_T$, so that $(\bar x_{N-1|k+1},\bar u_{N-1|k+1})\in\bar{\mathbb{X}}\times\bar{\mathbb{U}}$ by Assumption~\ref{assm:stability_3}(i), and $\delta_{N-1|k+1}\le\delta_{\max}$. Let $\eta^*_{k+1}$ and $\delta^*_{0|k+1}$ be the solution applied at $k+1$. Then
\begin{align*}
E(\gamma_{k+1})
&\overset{\eqref{eqn:feedback_curve}}{\le} E(\gamma^{\mathrm{tail}}_{k+1})
\overset{\eqref{eqn:tail_energy}}{\le}(1-\eta^*_{k+1})E(\gamma^{\mathrm{init}}_{k+1})
\overset{\eqref{eqn:probh_d0}}{=}\delta^{*2}_{0|k+1},\\
\delta^{*2}_{0|k+1}
&\le E(\gamma^{\mathrm{init}}_{k+1})
\overset{\eqref{eqn:homothetic_init}}{\le}\psi(\delta^{*2}_{0|k})\le\delta_{\max}^2,
\end{align*}
which completes the induction.

For ISS, $E(\gamma_{k+1})\le E(\gamma^{\mathrm{init}}_{k+1})$ and the first inequality in~\eqref{eqn:homothetic_init} give the energy recursion in the proof of Theorem~\ref{thm:ISS}. The candidate above has the same cost as in the proof of Lemma~\ref{lem:V_bounds}, so~\eqref{eqn:V_decrease} holds for the optimal cost of Problem~\ref{Prob:robust_MPC_homothetic}. Its nominal states and inputs lie in the compact set $\mathbb{X}\times\mathbb{U}$, and if $\bar x_{0|k}\in\mathbb{X}_T$, applying $\bar\kappa$ is feasible since $\delta_{i|k}\le\delta_{\max}$. Hence,~\eqref{eqn:V_bounds} and Lemma~\ref{lem:nominal_distance} follow as in their proofs, and the proof of Theorem~\ref{thm:ISS} applies.
\end{proof}

\section{Tightening-Aware RCCM Synthesis}\label{sec:RCCM_computation}
\rv{Finding a dual metric $W$ and a function $Y$ that satisfy~\eqref{eqn:metric_inequality}
for all $(x,u,w)\in\mathbb{X}\times\mathbb{U}\times\mathbb{W}$} is a feasibility problem, and its
solution is not unique. Different feasible pairs $(W,Y)$ lead to different tube sizes, and an
arbitrary feasible pair can result in conservative constraint tightening. In the
continuous-time setting of~\cite{ZhaoGridding}, the metric is therefore chosen by minimizing an
$\mathcal{L}_\infty$-gain bound from the disturbance to weighted state and input deviations,
which yields a Euclidean tube that is refined afterwards for individual variables. Here, we
instead minimize a common upper bound on the constraint-tightening constants $c^x_j$ and $c^u_j$
of Proposition~\ref{prop:Constraint_satisfaction}, jointly with $W$ and $Y$, so that the
synthesis directly targets the tightening in Problem~\ref{Prob:robust_MPC}.
\begin{problem}\label{prob:rccm}
Given $\alpha\in(0,1)$, let
$\hat w_v:=w_v/\|\bar w\|$ for $w_v\in\operatorname{vert}(\mathbb{W})$. Find smooth symmetric $W:\mathbb{R}^{n_x}\to\mathbb{R}^{n_x\times n_x}$, continuous
$Y:\mathbb{R}^{n_x}\to\mathbb{R}^{n_u\times n_x}$, $D\succeq0$ and
$t\in\mathbb{R}$ that solve
\begin{subequations}\label{eqn:rccm_synthesis}
\begin{align}
\min_{W,\,Y,\,D,\,t}\ \ & t \nonumber\\
\text{s.t.}\ \ & \eqref{eqn:metric_inequality},\ \ \forall\,(x,u,w)\in\mathbb{X}\times\mathbb{U}\times\mathbb{W}, \label{eqn:rccm_lmi}\\
&   W(x) \succ 0,\ \ \forall\, x\in\nb{\mathbb{X}_{\mathrm M}}, \label{eqn:rccm_p_D}\\
& \hat w_v^\top D\,\hat w_v \le 1,\ \ \forall\, w_v\in\operatorname{vert}(\mathbb{W}), \label{eqn:rccm_norm}\\
& t\geq H^x_j(x)\, W(x)\, H^x_j(x)^\top,\ \ \forall\, x\in\mathbb{X}, \label{eqn:rccm_tx}\\
& \begin{bmatrix}
    t & H^u_j(u)\, Y(x) \\
    * & W(x)
  \end{bmatrix}\succeq 0,\ \ \forall\,(x,u)\in\mathbb{X}\times\mathbb{U}, \label{eqn:rccm_tu}
\end{align}
\end{subequations}
for all $j\in\mathbb{I}_{[1,N_x]}$ in \eqref{eqn:rccm_tx} and $j\in\mathbb{I}_{[1,N_u]}$ in
\eqref{eqn:rccm_tu}.
\end{problem}
\nb{The set $\Omega := \{x \in \mathbb{R}^{n_x} \mid W(x) \succ 0\}$ is open, since $W$ is continuous, and contains
$\mathbb{X}_{\mathrm M}$ by~\eqref{eqn:rccm_p_D}. Hence, $M = W^{-1}$ defines a metric on $\Omega$ as in Definition~\ref{def:riemannian_metric}. Moreover, since $W$
is continuous and $\mathbb{X} \subseteq \mathbb{X}_{\mathrm M}$ are compact, Assumption~\ref{assm:metric_bounds} holds with
\begin{equation*}
\begin{aligned}
  \underline{m}^{-1} &:= \max_{x \in \mathbb{X}} \lambda_{\max}\big(W(x)\big),\\
  \overline{m}^{-1}  &:= \min_{x \in \mathbb{X}_{\mathrm M}} \lambda_{\min}\big(W(x)\big),
\end{aligned}
\end{equation*}
which are evaluated for the synthesized $W$ after solving Problem~\ref{prob:rccm}. If the nominal dynamics are linear}, \rv{with} $f(x,u)=Ax+Bu$, and the constraints are polytopic, then \rv{$W$ and $Y$ can be restricted} to constant matrices\rv{. In this case,} Problem~\ref{prob:rccm} reduces to a finite set of linear matrix inequalities, \rv{which form} a convex semidefinite program (SDP). If $f$ is polynomial and $W$ and $Y$ are parameterized as polynomial matrices, sum-of-squares (SOS) relaxations turn the state-dependent constraints into a finite-dimensional SDP. The following proposition shows that the objective $t$ in Problem~\ref{prob:rccm} upper-bounds the constraint tightening constants.

\begin{proposition}\label{prop:tightening_bound}
Let $(W,Y,D,t)$ be feasible for Problem~\ref{prob:rccm}, and let $M=W^{-1}$ and
$K=YW^{-1}$. The constants $c^x_j$ and $c^u_j$ in Remark~\ref{rem:constraint_prop} can be chosen such that they satisfy
\begin{equation}\label{eqn:tightening_bound}
c^x_j\leq\sqrt{t},\quad j\in\mathbb{I}_{[1,N_x]},\qquad
c^u_j\leq\sqrt{t},\quad j\in\mathbb{I}_{[1,N_u]},
\end{equation}
and hence $c^x_j\delta_{\max},\,c^u_j\delta_{\max}\leq\sqrt{t}\,\|\bar w\|/\sqrt{\alpha}$.
\end{proposition}

\begin{proof}
Since $M^{-1/2}$ is symmetric with $M^{-1/2}M^{-1/2}=M^{-1}=W$, it holds for any row vector $v$
that $\|vM^{-1/2}(x)\|^2=v\,W(x)\,v^\top$. For the state constraints, this gives
\[
\big\|H^x_j(x)M^{-\frac12}(x)\big\|^2=H^x_j(x)\,W(x)\,H^x_j(x)^\top\overset{\eqref{eqn:rccm_tx}}{\leq}t
\]
for all $x\in\mathbb{X}$. Taking the maximum over $\mathbb{X}$ yields $c^x_j\leq\sqrt t$.
For the input constraints, $K=YW^{-1}$ gives $KWK^\top=YW^{-1}Y^\top$, so
\begin{align*}
&\big\|H^u_j(u)K(x)M^{-1/2}(x)\big\|^2\\
&\qquad=H^u_j(u)\,Y(x)W^{-1}(x)Y(x)^\top H^u_j(u)^\top .
\end{align*}
Since $W(x) \succ0$ by \eqref{eqn:rccm_p_D}, the Schur complement of
$W(x)$ in \eqref{eqn:rccm_tu} shows that \eqref{eqn:rccm_tu} is equivalent to
\[
t-H^u_j(u)\,Y(x)\,W^{-1}(x)\,Y(x)^\top H^u_j(u)^\top\geq0 .
\]
Hence $\|H^u_j(u)K(x)M^{-1/2}(x)\|^2\leq t$ for all $(x,u)\in\mathbb{X}\times\mathbb{U}$, and taking the maximum yields $c^u_j\leq\sqrt t$.

It remains to bound $\delta_{\max}$. Since $D\succeq0$ by \eqref{eqn:metric_inequality}, the map $w\mapsto w^\top Dw$ is convex, so its maximum over the box $\mathbb{W}$ is attained at a vertex. Together with \eqref{eqn:rccm_norm}, this gives
\[
b_w=\max_{w_v\in\operatorname{vert}(\mathbb{W})}w_v^\top D\,w_v\le\|\bar w\|^2,
\]
and hence $\delta_{\max}=\sqrt{b_w/\alpha}\leq\|\bar w\|/\sqrt\alpha$ by \eqref{eqn:tightening_constant}.
\end{proof}

\rv{Hence, solving Problem~\ref{prob:rccm} minimizes an upper bound on} the input and state constraint tightening in \eqref{eqn:prob2_c3}, \eqref{eqn:prob2_c4} and \eqref{eqn:probh_c3}, \eqref{eqn:probh_c4}.

\begin{remark}\label{rem:hyperparameters}
\rv{Since $\alpha$ enters~\eqref{eqn:metric_inequality} bilinearly with $W$, Problem~\ref{prob:rccm}
is solved for fixed $\alpha$, and a line search over a few values selects the one with the
smallest tightening $\max_j\{c^x_j\delta_{\max},c^u_j\delta_{\max}\}$, which is bounded by
$\sqrt{t/\alpha}\,\|\bar w\|$ by Proposition~\ref{prop:tightening_bound}.} A larger $\alpha$ shrinks $\delta_{\max}$ but demands a more aggressive feedback
$K$, which increases the input tightening. \rv{The functions} $W$ and $Y$ need not depend on the full state. It is often sufficient to
let them depend only on the states through which the nonlinearity enters the dynamics, which
reduces the size of the SOS program considerably.
\end{remark}

\begin{remark}\label{rem:normalization}
The RCCM condition~\eqref{eqn:metric_inequality} is invariant under scaling\rv{.
If} $(W,Y,D)$ satisfies~\eqref{eqn:metric_inequality}, then
so does $(aW,aY,D/a)$ for any $a>0$\rv{. Hence,} a normalization is
required. Normalizing with the relative bounds $\hat w$
in~\eqref{eqn:rccm_norm}, rather than with $\bar w$, keeps $W$ and
$D$ of order one without changing the constraint tightening
$c^x_j\delta_{\max}$, $c^u_j\delta_{\max}$. Likewise, writing the constraints
in normalized form, \rv{such as} $h^x(x)=L_x x-\mathbf{1}\le 0$ and
$h^u(u)=L_u u-\mathbf{1}\le 0$ with each row of $L_x$ and $L_u$ scaled by its
bound, makes $c^x_j$ and $c^u_j$ relative to the constraint bounds\rv{. A}
single objective $t$ \rv{then} weighs all constraints equally regardless of their
units. 
\end{remark}

\section{Geodesic-Free Curve Selection}\label{sec:implementation}
\begin{figure}[t!]
\centering
  \ifshowtikz\definecolor{rNom}{RGB}{0,114,178}
\definecolor{rTrue}{RGB}{213,94,0}
\definecolor{rGreen}{RGB}{0,158,115}
\definecolor{rBlue}{RGB}{86,180,233}
\definecolor{rPink}{RGB}{204,121,167}
\begin{tikzpicture}[font=\footnotesize, scale=0.9,
  dotpt/.style={circle, fill, inner sep=1.3pt},
  hermcurve/.style={line width=1.1pt, draw=rGreen},
  linecurve/.style={line width=1.1pt, densely dashed, draw=rBlue},
  tailcurve/.style={line width=1.6pt, draw=rPink}]
  % (a) initialization rule
  \node[font=\footnotesize\bfseries] at (1.6,2.15) {(a) Initialization rule};
  \draw[hermcurve] (0,0) .. controls (0.6,1.6) and (2.2,-0.7) .. (3.2,1.2);
  \draw[linecurve] (0,0) -- (3.2,1.2);
  \node[dotpt, fill=rNom] at (0,0) {};
  \node[dotpt, fill=rTrue] at (3.2,1.2) {};
  \node[below] at (0,0) {$\bar x^*_{1|k-1}$};
  \node[above] at (3.2,1.2) {$x_k$};
  \node[text=rGreen] at (0.55,1.25) {$\gamma^{\mathrm{p}}_k$};
  \node[text=rBlue] at (1.35,0.85) {line};
  % (b) feedback rule
  \begin{scope}[xshift=4.5cm]
    \node[font=\footnotesize\bfseries] at (1.6,2.15) {(b) Feedback rule};
    \draw[line width=0.7pt, draw=black!35]
      (0,0) .. controls (0.6,1.6) and (1.2,0.9) .. (1.55,0.15);
    \draw[tailcurve] (1.55,0.15) .. controls (1.9,-0.6) and (3.4,-0.4) .. (3.2,1.2);
    \draw[linecurve] (1.55,0.15) -- (3.2,1.2);
    \node[dotpt, fill=black!50] at (0,0) {};
    \node[dotpt, fill=rNom] at (1.55,0.15) {};
    \node[dotpt, fill=rTrue] at (3.2,1.2) {};
    \node[below] at (0,0) {$\bar x^*_{1|k-1}$};
    \node[below left] at (1.55,0.15) {$\bar x^*_{0|k}$};
    \node[above] at (3.2,1.2) {$x_k$};
    \node[text=rPink] at (2.65,-0.55) {$\gamma^{\mathrm{tail}}_k$};
    \node[text=rBlue] at (2.15,1.0) {line};
  \end{scope}
\end{tikzpicture}%
  \else\fbox{\parbox{0.9\linewidth}{\centering\vspace{1cm}TikZ figure \texttt{\detokenize{figures/line_illustration}} (hidden for fast compile)\vspace{1cm}}}%
  \fi
\caption{\rv{Both rules select the curve with the smaller energy. (a) Initialization curve, $\gamma^{\mathrm{p}}_k$ or the line. (b) Feedback curve, $\gamma^{\mathrm{tail}}_k$ or the line.}}
\label{fig:rules}
\end{figure}
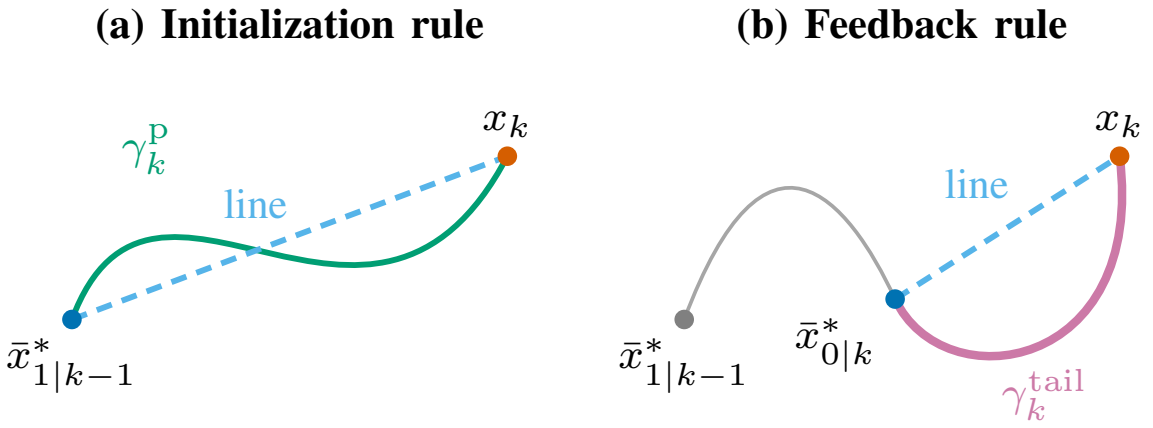

The closed-loop guarantees of Section~\ref{sec:MPC} require, at every $k\ge1$, an admissible initialization curve $\gamma^{\rm init}_k\in\mathcal A_k$ for~\eqref{eqn:prob2_c6} and a feedback curve $\gamma_k\in\Gamma(\bar x^*_{0|k},x_k)$ satisfying~\eqref{eqn:feedback_curve}. This section shows that both can be obtained by two \emph{energy comparisons with a straight line}, using only curves that the closed loop already generates (Fig.~\ref{fig:rules}), so that no geodesic and no curve optimization are required. \rv{The propagated curve carries the contraction property~\eqref{eqn:robust_property}, and the straight line removes detours, as required by Assumption~\ref{assm:no_detour}.}

%------------------------------------------------------------------------------
\subsection{Straight Lines}\label{sec:lines}
The straight line from $a\in\mathbb{R}^{n_x}$ to $b\in\mathbb{R}^{n_x}$ is
\begin{equation}\label{eqn:line}
\gamma^{\mathrm{line}}_{a,b}(s):=a+s\,(b-a),\qquad s\in[0,1].
\end{equation}
\rv{Its energy is bounded in terms of} the
squared Euclidean distance between the endpoints.

\begin{lemma}\label{lem:line_energy}
Suppose that Assumptions~\ref{assm:constraint_sets} and~\ref{assm:metric_bounds} hold.
Then, for all $a,b\in\mathbb{X}$,
\begin{equation}\label{eqn:line_energy}
E\big(\gamma^{\mathrm{line}}_{a,b}\big)\le\overline m\,\|b-a\|^2 .
\end{equation}
\end{lemma}
\begin{proof}
For all $s\in[0,1]$, $\gamma^{\mathrm{line}}_{a,b}(s)\in\operatorname{conv}(\mathbb{X})\subseteq\mathbb{X}_{\mathrm{M}}$, and its
velocity is the constant $b-a$, so the upper bound in~\eqref{eq:metric_bounds} gives
$(b-a)^\top M(\gamma^{\mathrm{line}}_{a,b}(s))(b-a)\le\overline m\|b-a\|^2$ for all
$s$. Integrating over $[0,1]$ gives~\eqref{eqn:line_energy}.
\end{proof}
%------------------------------------------------------------------------------
\subsection{Initialization Rule: Propagate or Line}\label{sec:init_rule}
Let $k\ge1$. The feedback curve $\gamma_{k-1}$ and its input curve
$\gamma^u_{k-1}$ applied at time $k-1$ are propagated through the nominal dynamics
as in~\eqref{eqn:propagated_curve},
\begin{equation*}
\gamma^{\mathrm{p}}_k(s)=f\big(\gamma_{k-1}(s),\gamma^u_{k-1}(s)\big)+s\,Gw_{k-1},
\qquad s\in[0,1],
\end{equation*}
where the disturbance is reconstructed from the measured state as
\begin{equation}\label{eqn:disturbance_reconstruction}
Gw_{k-1}=x_k-f(x_{k-1},u_{k-1}).
\end{equation}
The initialization curve is the propagated curve or the straight line between the
same endpoints, whichever has the smaller energy\rv{, that is,}
\begin{equation}\label{eqn:init_rule}
\gamma^{\mathrm{init}}_k:=\begin{cases}
\gamma^{\mathrm{p}}_k, & \text{if } E(\gamma^{\mathrm{p}}_k)
\le E\big(\gamma^{\mathrm{line}}_{\bar x^*_{1|k-1},x_k}\big),\\
\gamma^{\mathrm{line}}_{\bar x^*_{1|k-1},x_k}, & \text{otherwise}.
\end{cases}
\end{equation}

\nb{\begin{proposition}\label{prop:init_rule}
For $k\ge1$, the curve~\eqref{eqn:init_rule} satisfies
$\gamma^{\mathrm{init}}_k\in\mathcal{A}_k$.
\end{proposition}

\begin{proof}
By Definition~\ref{def:curves} and Theorem~\ref{thrm:robust_contraction},
$\gamma^{\mathrm{p}}_k$ lies in the convex set $\mathbb{X}_{\mathrm M}\subseteq\Omega$,
and hence so does the straight line between its endpoints. Thus, both candidates
in~\eqref{eqn:init_rule} lie in $\Gamma(\bar x^*_{1|k-1},x_k)$, and
$E(\gamma^{\mathrm{init}}_k)=\min\{E(\gamma^{\mathrm{p}}_k),
E(\gamma^{\mathrm{line}}_{\bar x^*_{1|k-1},x_k})\}\le E(\gamma^{\mathrm{p}}_k)$, \rv{and hence}
$\gamma^{\mathrm{init}}_k\in\mathcal{A}_k$ by~\eqref{eqn:admissible}.
\end{proof}}
%------------------------------------------------------------------------------
\subsection{Feedback Rule: Tail or Line}\label{sec:feedback_rule}
After Problem~\ref{Prob:robust_MPC} is solved, the selected nominal state
$\bar x^*_{0|k}=\gamma^{\mathrm{init}}_k(\eta^*_k)$ splits $\gamma^{\mathrm{init}}_k$ in
two pieces. The second piece, from $\bar x^*_{0|k}$ to $x_k$, is the
tail~\eqref{eqn:tail}. The feedback curve is the tail or the straight line between
the same endpoints, whichever has the smaller energy\rv{, that is,}
\begin{equation}\label{eqn:feedback_rule}
\gamma_k:=\begin{cases}
\gamma^{\mathrm{tail}}_k, & \text{if } E(\gamma^{\mathrm{tail}}_k)
\le E\big(\gamma^{\mathrm{line}}_{\bar x^*_{0|k},x_k}\big),\\
\gamma^{\mathrm{line}}_{\bar x^*_{0|k},x_k}, & \text{otherwise},
\end{cases}
\end{equation}
for $k\ge1$, and $\gamma_0:=\gamma^{\mathrm{line}}_{\bar x^*_{0|0},x_0}$, see
Remark~\ref{rem:selections}. The input is then computed along $\gamma_k$
by~\eqref{eqn:feedback_input}.

\nb{\begin{proposition}\label{prop:feedback_rule}
Suppose that Assumptions~\ref{assm:constraint_sets} and~\ref{assm:metric_bounds}
hold and let $\gamma_k$ be given by~\eqref{eqn:feedback_rule}, with
$\gamma^{\mathrm{init}}_k$ given by~\eqref{eqn:init_rule}. Then, for $k\ge1$,
$\gamma_k\in\Gamma(\bar x^*_{0|k},x_k)$ and
\begin{equation}\label{eqn:fb_tail}
E(\gamma_k)\le E(\gamma^{\mathrm{tail}}_k),
\end{equation}
and, for all $k\in\mathbb{N}$ with $x_k\in\mathbb{X}$,
\begin{equation}\label{eqn:fb_line}
E(\gamma_k)\le\overline m\,\|\bar x^*_{0|k}-x_k\|^2,
\end{equation}
\rv{so that} Assumption~\ref{assm:no_detour} holds with $m_\gamma=\overline m$.
\end{proposition}

\begin{proof}
For $k\ge1$, both candidates run from $\gamma^{\mathrm{init}}_k(\eta^*_k)=\bar x^*_{0|k}$
to $\gamma^{\mathrm{init}}_k(1)=x_k$, and $\gamma^{\mathrm{init}}_k$ lies in the convex set
$\mathbb{X}_{\mathrm M}$ by the proof of Proposition~\ref{prop:init_rule}. Hence, the
tail and the line lie in $\mathbb{X}_{\mathrm M}\subseteq\Omega$, so
$\gamma_k\in\Gamma(\bar x^*_{0|k},x_k)$. By~\eqref{eqn:feedback_rule},
$E(\gamma_k)=\min\{E(\gamma^{\mathrm{tail}}_k),
E(\gamma^{\mathrm{line}}_{\bar x^*_{0|k},x_k})\}$, which gives~\eqref{eqn:fb_tail}
and $E(\gamma_k)\le E(\gamma^{\mathrm{line}}_{\bar x^*_{0|k},x_k})$. Since
$\bar x^*_{0|k}\in\bar{\mathbb{X}}\subseteq\mathbb{X}$, the latter
gives~\eqref{eqn:fb_line} by Lemma~\ref{lem:line_energy} if $x_k\in\mathbb{X}$. For
$k=0$, $\gamma_0$ is a straight line, so~\eqref{eqn:fb_line} follows directly from
Lemma~\ref{lem:line_energy}.
\end{proof}}
%------------------------------------------------------------------------------
\subsection{Algorithms and Guarantees}\label{sec:algorithms}
The offline design and the online loop are summarized in
Algorithms~\ref{alg:offline_design} and~\ref{alg:online} and illustrated in
Fig.~\ref{fig:rules}. The curves used are listed in Table~\ref{tab:curves}.

\begin{algorithm}[t]
\caption{Offline design}\label{alg:offline_design}
\begin{algorithmic}[1]
\Require $f$, $G$, $h^x$, $h^u$, $\bar w$, $r^x$, $r^u$, $\alpha\in(0,1)$.
\State Solve Problem~\ref{prob:rccm} for $W$, $Y$, $D$ and set
$K:=YW^{-1}$.
\State Compute $\underline m$, $\overline m$ (after Problem~\ref{prob:rccm}), $\delta_{\max}$, $c^x$, $c^u$
(\eqref{eqn:tightening_constant}, Remark~\ref{rem:constraint_prop}).
\State Select $\ell$, $\ell_N$, $\mathbb{X}_T$ (Assumptions~\ref{assm:stability_1}--\ref{assm:stability_3}).
\end{algorithmic}
\end{algorithm}

\begin{algorithm}[t]
\caption{Online geodesic-free tube MPC at time $k$}\label{alg:online}
\begin{algorithmic}[1]
\Require Measured state $x_k$, for $k\ge1$, the curves $\gamma_{k-1}$,
$\gamma^u_{k-1}$ and $\bar x^*_{1|k-1}$ of time $k-1$.
\If{$k=0$}
\State Solve Problem~\ref{Prob:robust_MPC} with the initialization in
Remark~\ref{rem:selections}.
\State $\gamma_0:=\gamma^{\mathrm{line}}_{\bar x^*_{0|0},x_0}$.
\Else
\State \emph{Propagate:} compute \rv{$Gw_{k-1}$} by~\eqref{eqn:disturbance_reconstruction}
and $\gamma^{\mathrm{p}}_k$ by~\eqref{eqn:propagated_curve}.
\State \emph{Initialization rule:} select $\gamma^{\mathrm{init}}_k$
by~\eqref{eqn:init_rule}.
\State Solve Problem~\ref{Prob:robust_MPC}, obtain $\eta^*_k$, $\bar x^*_{0|k}$,
$\bar u^*_{0|k}$.
\State \emph{Tail:} $\gamma^{\mathrm{tail}}_k$ by~\eqref{eqn:tail}.
\State \emph{Feedback rule:} select $\gamma_k$ by~\eqref{eqn:feedback_rule}.
\EndIf
\State Compute $\gamma^u_k$ and $u_k=\gamma^u_k(1)$ by~\eqref{eqn:feedback_input};
apply $u_k$.
\State Store $\gamma_k$, $\gamma^u_k$ and $\bar x^*_{1|k}$.
\end{algorithmic}
\end{algorithm}

\begin{table}[t]
\centering
\caption{Curves used in the scheme.}
\label{tab:curves}
\footnotesize
\setlength{\tabcolsep}{3pt}
\renewcommand{\arraystretch}{1.25}
\begin{tabular}{@{}lll@{}}
\hline
Symbol & Name & From $\to$ to \\
\hline
$\gamma^{\mathrm{p}}_k$ & propagated curve, \eqref{eqn:propagated_curve} & $\bar x^*_{1|k-1}\to x_k$ \\
$\gamma^{\mathrm{line}}_{a,b}$ & straight line, \eqref{eqn:line} & $a\to b$ \\
$\gamma^{\mathrm{init}}_k$ & initialization curve, \eqref{eqn:init_rule} & $\bar x^*_{1|k-1}\to x_k$ \\
$\gamma^{\mathrm{tail}}_k$ & tail of $\gamma^{\mathrm{init}}_k$, \eqref{eqn:tail} & $\bar x^*_{0|k}\to x_k$ \\
$\gamma_k$ & feedback curve, \eqref{eqn:feedback_rule} & $\bar x^*_{0|k}\to x_k$ \\
$\gamma^u_k$ & input curve, \eqref{eqn:feedback_input} & $\bar u^*_{0|k}\to u_k$ \\
\hline
\end{tabular}
\end{table}

\nb{
\begin{corollary}\label{cor:rules}
Suppose that $x_0\in\mathbb{X}$ and that the hypotheses of Theorem~\ref{thm:ISS} hold,
except Assumption~\ref{assm:no_detour} and the conditions on $\gamma_k$ and
$\gamma^{\mathrm{init}}_k$, which are instead generated by Algorithm~\ref{alg:online}.
Then, for all $k\in\mathbb{N}$, Problem~\ref{Prob:robust_MPC} is feasible and the true
closed-loop state and input satisfy $(x_k,u_k)\in\mathbb{X}\times\mathbb{U}$,
and~\eqref{eqn:ISS_bound} holds with $m_\gamma=\overline m$.
\end{corollary}
\begin{proof}
By Remark~\ref{rem:selections} and Propositions~\ref{prop:init_rule}
and~\ref{prop:feedback_rule}, the curves of Algorithm~\ref{alg:online} satisfy
$\gamma_k\in\Gamma(\bar x^*_{0|k},x_k)$, $E(\gamma_0)\le\delta_{\max}^2$,
$\gamma^{\mathrm{init}}_k\in\mathcal{A}_k$ and~\eqref{eqn:feedback_curve} for $k\ge1$,
and Assumption~\ref{assm:no_detour} with $m_\gamma=\overline m$. Hence,
Theorems~\ref{thrm:recursive_feasibility}--\ref{thm:ISS} apply.
\end{proof}
}

All guarantees hold with the same $\alpha$, $D$ and $\delta_{\max}$ as in Section~\ref{sec:MPC}\rv{. Hence,} the geodesic-free rules do not enlarge the worst-case tube. For the homothetic tube, a curve with lower energy, \rv{such as} a minimizing geodesic, can still reduce the initial tube \rv{size} $\delta_{0|k}$ in~\eqref{eqn:probh_d0}, see Remark~\ref{rem:selections}(iii).

\begin{remark}\label{rem:cost}
The scheme only requires the evaluation of curves and of the
integrals~\eqref{eqn:riemannian_energy} and~\eqref{eqn:feedback_input} along them.
A standard way to represent curves on $[0,1]$ is by Chebyshev polynomials, with
integrals evaluated by Clenshaw--Curtis
quadrature~\cite{gong2009chebyshev,trefethen2008gauss}. We use this representation
\rv{in Section~\ref{sec:example}, with curves of degree $N_\gamma=2N_w+1$, $N_w+1$
quadrature nodes for the energy and $2N_w+1$ for the input.} \rv{Implementation details are given in} Appendix~\ref{app:implementation}.
\end{remark}

% =====================================================================
% sec_example.tex  --  Numerical example (comparison of four tube MPC schemes)
% Include in the main file with:   \input{sec_example}
% Required in the preamble (IEEEtran-compatible):
%   \usepackage[caption=false,font=footnotesize]{subfig}
% Red text in [brackets] marks values/statements to be filled in from the simulations.
% =====================================================================
\newcommand{\fillin}[1]{{\color{red}[#1]}}
% =====================================================================
% sec_example.tex  --  Numerical examples (replaces the current Section "Numerical Example")
% Values in \fillin{...} are placeholders (red) to be filled in / checked from the final runs.
% Uses \lgline, \lgfill and the colors cTrue, cNom, cTig, cTerm, cObs defined in the main file.
% New bib keys (add to sample.bib if missing): strasser2026safedmd, andersson2019casadi,
%   wachter2006implementation, lofberg2004yalmip, kohler2020nonlinear (terminal-ingredient toolbox).
% =====================================================================
\newcommand{\lgline}[2]{\tikz[baseline=-0.6ex]\draw[#1,line width=0.9pt] (0,0)--(0.45,0);~#2}
\newcommand{\lgfill}[2]{\tikz[baseline=-0.6ex]\draw[#1,fill=#1!25,line width=0.5pt] (0,-0.08) rectangle (0.3,0.12);~#2}
\section{Numerical Examples}\label{sec:example}
We illustrate the scheme on two examples and compare it with the contraction-based tube MPC schemes
of~\cite{sasfi2023robust,higuchi2026contractionbasedmodelpredictivecontrol}. The first example, a
pendulum \rv{with a state-dependent metric}, focuses on the computational effort of the geodesic-free implementation. The second, an
omnidirectional robot \rv{with a constant metric} taken from~\cite{higuchi2026contractionbasedmodelpredictivecontrol}, focuses
on the tightening-aware synthesis with nonconvex obstacle constraints. All computations were performed
in MATLAB with CasADi~\cite{Andersson2019casadi} and IPOPT~\cite{Waechter2006ipopt} for the MPC
problems and YALMIP~\cite{lofberg2004yalmip} with MOSEK for Problem~\ref{prob:rccm}. The code is available at \url{https://github.com/todejong/A-Tight-Tube-MPC-Framework-via-Robust-Control-Contraction-Metrics-Without-Online-Geodesics}.

\subsection{Compared Schemes}\label{sec:schemes}
\rv{The following four schemes} use the same prediction model, constraints, horizon and weights $Q$, $R$\rv{.}
\begin{itemize}
\item[T1] The rigid tube MPC, Problem~\ref{Prob:robust_MPC}, with Algorithm~\ref{alg:online}.
\item[T2] The homothetic tube MPC, Problem~\ref{Prob:robust_MPC_homothetic}, with Algorithm~\ref{alg:online}.
\item[T3] \rv{For the pendulum,} the discrete-time counterpart of the homothetic tube MPC~\cite[(18)]{sasfi2023robust}, without parameter adaptation and with the same $M$, $K$ and $c_j$ as T1 and T2. The tube dynamics~\cite[(13d)]{sasfi2023robust} become $\delta_{i+1|k}=(\sqrt{1-\rho_c}+L_{\mathbb W})\delta_{i|k}+\max_{w_v\in\operatorname{vert}(\mathbb W)}\|Gw_v\|_{M(\bar x_{i+1|k})}$, \rv{where the largest valid $\rho_c$ in~\eqref{eqn:length_bounds} and $L_{\mathbb W}$, see~\cite[(A.7)]{sasfi2023robust}, are evaluated on a grid. This gives $\rho_c=0.1813=\alpha$, since~\eqref{eqn:metric_inequality} implies~\eqref{eqn:length_bounds} with $\rho_c=\alpha$ and no larger rate is valid on the grid.} The initial condition~\cite[(18e)]{sasfi2023robust} is imposed as $E(\gamma_k)\le\delta_{0|k}^2$ with the curve $\gamma_k$ as a decision variable, and the tightening and terminal ingredients follow~\cite[(18d), Prop.~11]{sasfi2023robust}.
\rv{For the robot,} Problem~1 and Algorithm~2 of~\cite{higuchi2026contractionbasedmodelpredictivecontrol}, with their metric, feedback, constants, tube penalty $\lambda=100$, terminal ingredients~\cite[Prop.~3]{higuchi2026contractionbasedmodelpredictivecontrol}, and computation time limit $T_s$.
\item[T4] The nominal NMPC, with the same model, cost, horizon and terminal ingredients computed for
the original constraints, without tube and tightening.
\end{itemize}
In T3 for the pendulum, the feedback is evaluated along the minimizing geodesic, computed with the
pseudospectral method of~\cite{leung2017nonlinear} using the code of~\cite{ZhaoGridding}.
We report the closed-loop cost $J_{\mathrm{cl}}:=\sum_{k=0}^{T_{\mathrm{sim}}-1}\|x_k-r^x\|_Q^2+\|u_k-r^u\|_R^2$
along the true trajectory, the tightening $c_j\delta$ relative to the constraint bound, and the
computation times per time step.

% ---------------------------------------------------------------------
\subsection{Pendulum}\label{sec:pendulum}
We consider a pendulum actuated by a torque $u_k$ at its pivot, with state $x_k:=\col(\omega_k,\theta_k)$,
where $\omega_k$ is the angular velocity and $\theta_k$ the angle, with $\theta=0$ hanging down and
$\theta=\pi$ upright. Forward-Euler discretization with sampling time $T_s$ gives the true system
\begin{equation}\label{eqn:example}
    x_{k+1} =
    \begin{bmatrix} 1-\frac{b_pT_s}{J} & 0 \\ T_s & 1 \end{bmatrix} x_k
    + \begin{bmatrix} \frac{T_s}{J} \\ 0 \end{bmatrix} u_k
    - \begin{bmatrix} \frac{m_pl_pgT_s}{2J}\sin(\theta_k) \\ 0 \end{bmatrix},
\end{equation}
where $J=\frac{m_pl_p^2}{3}$, $m_p$ and $l_p$ are the mass and length, $g$ is the gravitational acceleration
and $b_p$ the friction coefficient. The prediction model $f$ replaces $\sin\theta$ by the odd polynomial
$p(\theta)=p_1\theta+p_3\theta^3+p_5\theta^5$, fitted on $|\theta|\le\theta_{\max}$ \rv{subject to} $p(\pi)=0$ and
$p'(\pi)=-1$, \rv{where $\theta_{\max}=3\pi/2$ is the angle bound in $\mathbb X$. Hence,} $r^x=\col(0,\pi)$, $r^u=0$ satisfies Assumption~\ref{assm:reference}. The model
mismatch enters only the velocity equation, \rv{which gives} $G=\col(1,0)$ in~\eqref{eqn:sys}, with
$\bar w=\frac{m_pl_pgT_s}{2J}\max_{|\theta|\le\theta_{\max}}|\sin\theta-p(\theta)|$
in~\eqref{eqn:disturbance_bounds}. Problem~\ref{prob:rccm} is solved by SOS with $W$ and $Y$ polynomial in
$\theta$ of degree $4$ and $6$, and a line search over $\alpha$ (Remark~\ref{rem:hyperparameters}) gives $\alpha=0.1813$. Since $W$ depends only on $\theta$
and $\theta_{k+1}=\theta_k+T_s\omega_k$ is not affected by the disturbance,
\rv{we take
$\mathbb{X}_{\mathrm M}:=\{x\in\mathbb{R}^{n_x} \mid |\theta|\le\theta_{\max}+T_s\,\omega_{\max},\ |\omega|\le 11.5\}$
in~\eqref{eqn:rccm_p_D}, where $\omega_{\max}=10$ is the velocity bound in $\mathbb{X}$.} The constants $\underline{m}$ and $\overline{m}$ of Assumption~\ref{assm:metric_bounds} are evaluated for the synthesized $W$ on a dense grid of $\theta$ over $\mathbb{X}$ and $\mathbb{X}_{\mathrm M}$, respectively.
The terminal ingredients of Assumption~\ref{assm:stability_3} are computed with~\cite{sNMPC2022} for the tightened constraints. The task is a full rotation from $x_0=\col(0,-\pi)$ to
$r^x$. All parameters are listed in Table~\ref{tab:parameters}.

\rv{The} curves are represented by Chebyshev polynomials and the rules~\eqref{eqn:init_rule} and~\eqref{eqn:feedback_rule} are evaluated with the quadrature of Appendix~\ref{app:implementation}. Hence, the initialization curve is fixed before the MPC problem is solved, and only the scalar $\eta_k$ is added \rv{as a decision variable}. \rv{In contrast, \cite{sasfi2023robust,higuchi2026contractionbasedmodelpredictivecontrol} bound the initial tube by the Riemannian distance between $x_k$ and $\bar x_{0|k}$. Implemented with the same Chebyshev polynomials, this} adds the coefficients $\mathbf{C}_k\in\mathbb{R}^{n_x\times(N_\gamma+1)}$ of a curve as decision variables and a constraint that is nonlinear in $\mathbf{C}_k$ through $M$. Fixing this curve to the straight line removes $\mathbf{C}_k$, but the constraint remains nonlinear in $\bar x_{0|k}$\rv{. Freezing} $M$ at $x_k$ makes it quadratic but no longer an upper bound on the distance, so the guarantees are lost. \rv{The proposed scheme} does not depend on such simplifications\rv{. For} a state-dependent metric, all constraints and the feedback are exact up to the quadrature errors in $\hat E$ and $\hat u_k$ \rv{and the Hermite interpolation~\eqref{eqn:hermite}}, which we quantify by
\begin{equation}\label{eqn:ex_errors}
\rv{\begin{gathered}
e_{\mathrm{init}}\coloneqq\max_{k}\frac{|E(\gamma^{\mathrm{init}}_k)-\hat E(\gamma^{\mathrm{init}}_k)|}{\delta_{\max}^2},\ \
e_u\coloneqq\max_k\frac{|u_k-\hat u_k|}{u_{\max}},\\
e_{\mathrm{ip}}\coloneqq\max_{k}\frac{|E(\gamma^{\mathrm{ip}}_k)-E(\gamma^{\mathrm{p}}_k)|}{\delta_{\max}^2},\,
e_E\coloneqq\max_{k}\frac{|E(\gamma_k)-\hat E(\gamma_k)|}{\delta_{\max}^2}
\end{gathered}}
\end{equation}
where $E$\rv{, $\gamma^{\mathrm{p}}_k$} and $u_k$ are evaluated on a fine reference grid and $\hat E$, $\hat u_k$ with the $N_w+1$ and $2N_w+1$ nodes
of~\eqref{eqn:energy_quad} and~\eqref{eqn:input_quad}.

\begin{table}[t]
\centering
\caption{Parameters of the examples.}
\label{tab:parameters}
\footnotesize
\setlength{\tabcolsep}{3pt}
\renewcommand{\arraystretch}{1.15}
\begin{tabular}{@{}lll@{}}
\toprule
 & Pendulum & Robot \\
\midrule
Model $f$ & \eqref{eqn:example} with $p(\theta)$ & SafEDMD~\cite{SafEDMD2026} \\
True system & \eqref{eqn:example} & \eqref{eqn:robot_ct} \\
$T_s$ & $1/30$\,s & $0.1$\,s \\
$m_p$, $l_p$, $g$, $b_p$ & $1$, $1$, $9.81$, $0.1$ & -- \\
$\mathbb X$ & $|\omega|\le 10$, $|\theta|\le 3\pi/2$ & $|p_{x,y}|\le2$, $|\theta|\le\frac{2\pi}{3}$, obst. \\
$\mathbb U$ & $|u|\le10$ & $|u_{1,2}|\le2$, $|u_3|\le\frac{\pi}{3}$ \\
$\bar w$ & $0.1083$ & $\col(0.0136, 0.0137)$ \\
$G$ & $\col(1,0)$ & $[e_1\ e_2]$ \\
$W$ & poly.\ in $\theta$ & constant \\
$Y$ & poly.\ in $\theta$ & poly.\ in $\sin\theta,\cos\theta$ \\
$\alpha$ & $0.1813$ & $0.4512$ \\
$\delta_{\max}$ & $0.2543$ & $0.0287$ \\
T3: $\rho_c$; $L_{\mathbb W}$ & $0.1813$; $1.4\cdot10^{-7}$ & $0.05$; -- \\
T3: $\bar\delta_f$ & $0.7225$ & -- \\
$N$; $Q$; $R$ & $40$; $\diag(1,10)$; $0.1$ & $20$; $I_3$; $10^{-3}I_3$ \\
$x_0$; $r^x$ & $\col(0,-\pi)$; $\col(0,\pi)$ & $\col(-1.8,-1.8,\frac{\pi}{2})$; $0$ \\
\bottomrule
\end{tabular}
\end{table}

\begin{table}[t]
\centering
\caption{Pendulum results. Tightening at $\max_k\delta^*_{0|k}$ ($\delta_{\max}$ for T1); the MPC time of T3 includes its warm start. Bold \rv{marks the} best among constraint-satisfying schemes.}
\label{tab:pendulum}
\footnotesize
\setlength{\tabcolsep}{3.5pt}
\renewcommand{\arraystretch}{1.12}
\begin{tabular}{@{}lcccc@{}}
\toprule
 & T1 & T2 & T3 & T4 \\[-1pt]
 & {\scriptsize rigid} & {\scriptsize homothetic} & {\scriptsize\cite{sasfi2023robust}} & {\scriptsize NMPC} \\
\midrule
\multicolumn{5}{@{}l}{\emph{Maximum tightening along the closed loop}} \\
\quad tube size \rv{$\max_k\delta^*_{0|k}$} & 0.2543 & \textbf{0.2541} & 0.7225 & -- \\
\quad state $\omega$ [\%]       & \textbf{5.6} & \textbf{5.6} & 15.9 & 0 \\
\quad state $\theta$ [\%]       & 2.8 & \textbf{2.7} & 7.8 & 0 \\
\quad input $u$ [\%]            & \textbf{17.0} & \textbf{17.0} & 48.3 & 0 \\
\midrule
\multicolumn{5}{@{}l}{\emph{Closed loop}} \\
\quad constraints satisfied     & yes & yes & yes & \textcolor{red}{no} \\
\quad cost $J_{\mathrm{cl}}$    & 6270.02 & \textbf{6208.94} & 6277.60 & 6156.37 \\
\midrule
\multicolumn{5}{@{}l}{\emph{Quadrature \rv{and interpolation} error, $N_w=20$, see~\eqref{eqn:ex_errors}}} \\
\quad \rv{init.\ curve $e_{\mathrm{init}}$}  & \rv{$4\cdot10^{-13}$} & \rv{$2\cdot10^{-13}$} & -- & -- \\
\quad \rv{feedback curve} $e_E$               & $3\cdot10^{-13}$ & $2\cdot10^{-13}$ & -- & -- \\
\quad \rv{interpolation $e_{\mathrm{ip}}$}    & \rv{$6\cdot10^{-14}$} & \rv{$6\cdot10^{-14}$} & -- & -- \\
\quad input $e_u$                             & $2\cdot10^{-16}$ & $2\cdot10^{-16}$ & -- & -- \\
\midrule
\multicolumn{5}{@{}l}{\emph{Time per step [ms]}} \\
\quad MPC problem, median       & \rv{\textbf{15.15}} & \rv{27.99} & \rv{115.92} & \rv{10.88} \\
\quad MPC problem, max          & \rv{\textbf{38.86}} & \rv{176.80} & \rv{263.26} & \rv{105.81} \\
\quad curves / geodesic, median & \rv{2.20} & \rv{\textbf{2.11}} & \rv{3.94} & -- \\
\quad curves / geodesic, max    & \rv{\textbf{6.83}} & \rv{7.54} & \rv{50.07} & -- \\
\quad total, median             & \rv{\textbf{17.42}} & \rv{30.06} & \rv{120.07} & \rv{10.88} \\
\quad total, max                & \rv{\textbf{41.14}} & \rv{178.47} & \rv{268.14} & \rv{105.81} \\
\bottomrule
\end{tabular}
\end{table}

\begin{figure*}[!t]
\centering
{\footnotesize
\lgline{cTrue}{true}\quad
\lgline{cNom}{nominal}\quad
\lgfill{cNom}{tube}\quad
\lgline{red,densely dashed}{constraint}\quad
\lgline{cTig,densely dotted}{tightened constraint}\quad
\lgfill{cTerm}{terminal set}\quad
\tikz[baseline=-0.6ex]\fill[black] (-0.06,-0.06) rectangle (0.06,0.06);~$x_0$\quad
\tikz[baseline=-0.6ex]\draw[red,thick] (-0.07,-0.07)--(0.07,0.07) (-0.07,0.07)--(0.07,-0.07);~NMPC infeasible}\\[3pt]
\subfloat[T1: rigid tube]{%
  \begin{tabular}{@{}c@{}}
  \includegraphics[width=0.235\textwidth]{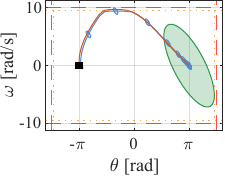}\\
  \includegraphics[width=0.235\textwidth]{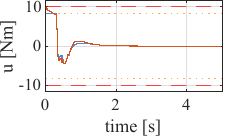}
  \end{tabular}\label{fig:T1}}
\hfill
\subfloat[T2: homothetic tube]{%
  \begin{tabular}{@{}c@{}}
  \includegraphics[width=0.235\textwidth]{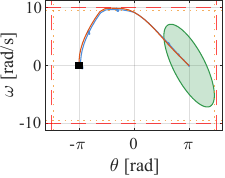}\\
  \includegraphics[width=0.235\textwidth]{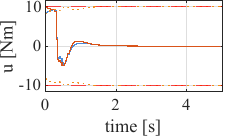}
  \end{tabular}\label{fig:T2}}
\hfill
\subfloat[T3: \cite{sasfi2023robust}]{%
  \begin{tabular}{@{}c@{}}
  \includegraphics[width=0.235\textwidth]{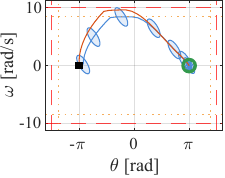}\\
  \includegraphics[width=0.235\textwidth]{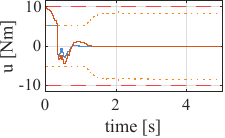}
  \end{tabular}\label{fig:T3}}
\hfill
\subfloat[T4: NMPC, no tightening]{%
  \begin{tabular}{@{}c@{}}
  \includegraphics[width=0.235\textwidth]{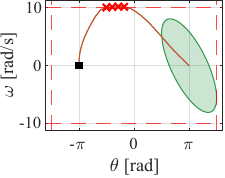}\\
  \includegraphics[width=0.235\textwidth]{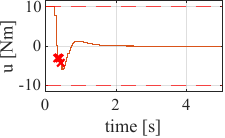}
  \end{tabular}\label{fig:NMPC}}
\caption{Pendulum, full rotation\rv{. Phase} plane (top) and input (bottom). Tubes $\delta^*_{0|k}$ are drawn every $0.2$\,s.
Tightened constraints use $\max_k\delta^*_{0|k}$ (top) and $\delta^*_{0|k}$ (bottom), with $\delta^*_{0|k}=\delta_{\max}$ in (a). The
nominal NMPC in (d) uses the same model, cost and horizon without tube or tightening. At the red crosses its
problem is infeasible and the previous prediction is applied.}
\label{fig:comparison}
\end{figure*}

Fig.~\ref{fig:comparison} and Table~\ref{tab:pendulum} show the results. T1--T3 satisfy all constraints, whereas the NMPC (T4) violates the velocity constraint. T1 requires a median of \rv{$17.4$\,ms} per time step, compared with \rv{$10.9$\,ms} for the NMPC and \rv{$120.1$\,ms} for T3. In T2, the current tube $\delta^*_{0|k}$ becomes small after the first second, so T2 operates closest to the velocity constraint and attains the lowest closed-loop cost among T1--T3. \rv{The cost of T2 and T1 is only $0.9\,\%$ and $1.8\,\%$ above that of the NMPC, respectively,} whose problem is infeasible in $4$ of the $150$ steps. \rv{T1} and T2 tighten the constraints $2.8$ times less than T3. \rv{Their curve operations take a median of $2.2$ and $2.1$\,ms, compared with $3.9$\,ms for} the geodesic computation of T3, with quadrature \rv{and interpolation} errors at machine precision.

T3 plans a considerably larger tube than T1 and T2, for two reasons. \rv{First, it propagates the length, as in Lemma~\ref{lem:energy_vs_length} plus a term $L_{\mathbb W}\delta_{i|k}\ge0$. Its fixed point $\bar\delta_f=0.7225$ at $r^x$, $2.84$ times $\delta_{\max}$ for the same $M$ and $K$, is used as terminal tube bound~\cite[Prop.~11]{sasfi2023robust}.} Second, as in~\cite{sasfi2023robust}, the tube size is not penalized and the nominal initial state is free. The optimizer therefore moves $\bar x_{0|k}$ towards the reference to reduce the cost, at the price of a larger $\delta_{0|k}$, up to $\bar\delta_f$. In T1 and T2, in contrast, $\bar x_{0|k}$ can only move along the initialization curve from $\bar x^*_{1|k-1}$ to $x_k$, whose energy bounds the tube, $E(\gamma_k)\le E(\gamma^{\mathrm{init}}_k)\le\delta_{\max}^2$. Hence, the tube is small whenever $\bar x^*_{1|k-1}$ and $x_k$ are close, and in T2 it shrinks along the closed loop, which in turn keeps $\bar x^*_{1|k-1}$ and $x_k$ close.
% ---------------------------------------------------------------------

% ---------------------------------------------------------------------
\subsection{Omnidirectional Robot}\label{sec:robot}
We consider the omnidirectional robot of~\cite{higuchi2026contractionbasedmodelpredictivecontrol},
\begin{equation}\label{eqn:robot_ct}
\begin{bmatrix}\dot p_x\\ \dot p_y\\ \dot\theta\end{bmatrix}
=\begin{bmatrix}u_1\cos\theta-u_2\sin\theta\\ u_1\sin\theta+u_2\cos\theta\\ u_3\end{bmatrix},
\end{equation}
with position $(p_x,p_y)$, heading $\theta$, forward and lateral velocities $u_1$, $u_2$ and angular velocity
$u_3$. As in~\cite{higuchi2026contractionbasedmodelpredictivecontrol}, the true system is the continuous-time model~\eqref{eqn:robot_ct} sampled with a zero-order hold. 
The prediction model $f$ is the bilinear Koopman model of~\cite{higuchi2026contractionbasedmodelpredictivecontrol},
learned with SafEDMD~\cite{SafEDMD2026} from $10^4$ samples of~\eqref{eqn:robot_ct} for each constant input
$u\in\{0,e_1,e_2,e_3\}$ with the observables $\col(p_x,p_y,\theta,\sin\theta,\cos\theta-1)$, and projected onto the
state coordinates. Since $\theta_{k+1}$ is predicted exactly, the mismatch acts on $(p_x,p_y)$ only, \rv{which gives} $G=[e_1\ e_2]$, and
$\bar w$ is the largest mismatch over $10^4$ uniform samples of $\mathbb X\times\mathbb U$. Hence, the guarantees hold under the assumption that this empirical bound satisfies~\eqref{eqn:disturbance_bounds}. T3 uses the proportional bound of~\cite{higuchi2026contractionbasedmodelpredictivecontrol} instead ($91.4\%$ empirical coverage). The state constraints contain three circular obstacles $h_j(x)=r_j-\|(p_x,p_y)-o_j\|\le0$, so $\mathbb X$ is nonconvex. Since $\mathbb{X}$ is contained in the obstacle-free box, it suffices to solve Problem~\ref{prob:rccm} on this box. Since $f$ is affine in $u$
and depends on $\theta$ only through $\sin\theta$ and $\cos\theta$, we choose $W$ constant and $Y$ polynomial in $(\mathrm{s}_\theta,\mathrm{c}_\theta):=(\sin\theta,\cos\theta)$.
Then~\eqref{eqn:metric_inequality} is affine in $u$, it suffices to impose it at the vertices of $\mathbb U$, and each vertex
gives an SOS constraint in $(\mathrm{s}_\theta,\mathrm{c}_\theta)$ on the arc $\mathrm{s}_\theta^2+\mathrm{c}_\theta^2=1$, $\mathrm{c}_\theta\ge\cos(2\pi/3)$, which is exact, \rv{that is,} without
approximating the trigonometric terms. Since $M$ is constant, the straight line is a geodesic and serves as initialization and feedback curve. The initialization curve in~\eqref{eqn:prob2_c6} and~\eqref{eqn:probh_c6} is therefore
\begin{align*}
  \gamma^{\mathrm{init}}_k(\eta_k) = (1-\eta_k) \bar{x}^*_{1|k-1} + \eta_kx_k,
\end{align*}
and the initial condition $\bar{x}_{0|k}=\gamma^{\mathrm{init}}_k(\eta_k)$ is linear in the decision
variables $(\bar{x}_{0|k},\eta_k)$. T3 instead imposes~\cite[(30d)]{higuchi2026contractionbasedmodelpredictivecontrol} with the Riemannian distance of its nearly constant polynomial metric, which we evaluate along the straight line with $M_k:=M(x_k)$ \rv{as}
\begin{align*}
  (x_k-\bar{x}_{0|k})^\top M_k\,(x_k-\bar{x}_{0|k}) \le \delta_{0|k}^2,
\end{align*}
\rv{which is} a quadratic constraint in $(\bar{x}_{0|k},\delta_{0|k})$\rv{. This favours T3, since freezing $M$ does not give an upper bound on the distance, but its metric varies by less than $10^{-6}$ over $\mathbb X$}. Both schemes apply the feedback along the same
curve,
$$
\gamma_k(s) = (1-s)\,\bar{x}^*_{0|k} + s\,x_k,
$$
with the state-dependent gain $K$ of~\cite{higuchi2026contractionbasedmodelpredictivecontrol} in T3. The terminal ingredients of T1 and T2 are computed using \cite{sNMPC2022}, those of T3 as in~\cite[Prop.~3]{higuchi2026contractionbasedmodelpredictivecontrol}.
\begin{table}[t]
\centering
\caption{Robot results. Tightening at the largest tube of the first plan \rv{($\delta_{\max}$ for T1, $\max_i\delta_{i|0}$ for T2, T3)}. Bold \rv{marks the} best among constraint-satisfying schemes.}
\label{tab:robot}
\footnotesize
\setlength{\tabcolsep}{3.5pt}
\renewcommand{\arraystretch}{1.12}
\begin{tabular}{@{}lcccc@{}}
\toprule
 & T1 & T2 & T3 & T4 \\[-1pt]
 & {\scriptsize rigid} & {\scriptsize homothetic} & {\scriptsize\cite{higuchi2026contractionbasedmodelpredictivecontrol}} & {\scriptsize NMPC} \\
\midrule
\multicolumn{5}{@{}l}{\emph{Tightening $c_j\,\delta$ at the largest tube of the first plan}} \\
\quad tube size $\delta$          & \rv{\textbf{0.0287}} & \rv{\textbf{0.0287}} & \rv{0.0497} & -- \\
\quad obstacles [cm]              & \textbf{4.28} & \textbf{4.28} & 9.55 & 0 \\
\quad inputs $u_1,u_2$ [\%]       & 9.6 & 9.6 & \textbf{2.7} & 0 \\
\quad input $u_3$ [\%]            & \textbf{0.1} & \textbf{0.1} & 2.5 & 0 \\
\midrule
\multicolumn{5}{@{}l}{\emph{Closed loop}} \\
\quad min.\ obstacle distance [cm] & 2.2 & 1.4 & 3.6 & \textcolor{red}{$-1.7$} \\
\quad cost $J_{\mathrm{cl}}$       & 40.73 & \textbf{38.72} & 64.32 & 38.46 \\
\midrule
\multicolumn{5}{@{}l}{\emph{Time per step [ms]}} \\
\quad MPC problem, median   & \rv{\textbf{22.0}} & \rv{30.8} & \rv{103.0} & \rv{13.9} \\
\quad MPC problem, max      & \rv{\textbf{29.7}} & \rv{46.5} & \rv{116.7} & \rv{24.4} \\
\quad input $u_k$, median   & \textbf{0.2}  & \textbf{0.2} & 0.3 & -- \\
\quad input $u_k$, max      & \rv{7.6}  & \rv{\textbf{2.4}} & \rv{2.5} & -- \\
\bottomrule
\end{tabular}
\end{table}
\begin{figure*}[!t]
\centering
{\footnotesize
\lgline{cTrue}{true}\quad
\lgline{cNom}{nominal}\quad
\lgfill{cNom}{tube}\quad
\lgfill{cObs}{obstacle}\quad
\lgline{red,densely dashed}{constraint}\quad
\lgline{cTig,densely dotted}{tightened constraint}\quad
\lgfill{cTerm}{terminal set}\quad
\tikz[baseline=-0.6ex]\draw[cTerm,line width=1pt] (0,0) circle (0.07);~terminal point\quad
\tikz[baseline=-0.6ex]\fill[black] (-0.06,-0.06) rectangle (0.06,0.06);~$x_0$\quad
\tikz[baseline=-0.6ex]\draw[red,thick] (-0.07,-0.07)--(0.07,0.07) (-0.07,0.07)--(0.07,-0.07);~NMPC infeasible}\\[3pt]
\subfloat[T1: rigid tube]{%
  \includegraphics[width=0.235\textwidth]{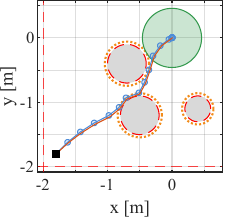}\label{fig:R1}}
\hfill
\subfloat[T2: homothetic tube]{%
  \includegraphics[width=0.235\textwidth]{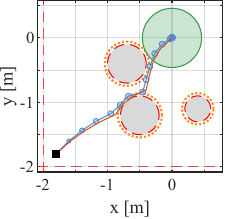}\label{fig:R2}}
\hfill
\subfloat[T3: \cite{higuchi2026contractionbasedmodelpredictivecontrol}]{%
  \includegraphics[width=0.235\textwidth]{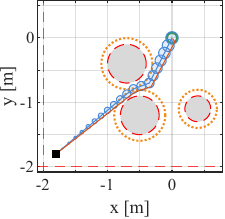}\label{fig:R4}}
\hfill
\subfloat[T4: NMPC, no tightening]{%
  \includegraphics[width=0.235\textwidth]{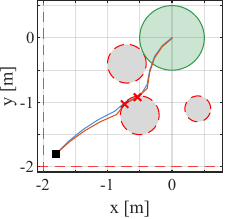}\label{fig:RNMPC}}
\caption{Robot with obstacle avoidance\rv{, position}. Nominal states and tubes of the first MPC solution.
Tightened obstacles use $\delta_{\max}$ in (a), (b) and the largest predicted tube in (c). The nominal NMPC
in (d) uses the same model, cost and horizon without tube or tightening. At the red crosses its optimization
problem is infeasible and the previous prediction is applied in open loop.}
\label{fig:robot_comparison}
\end{figure*}
Fig.~\ref{fig:robot_comparison} and Table~\ref{tab:robot} show the results. T1--T3 remain recursively feasible and satisfy all constraints in closed loop, whereas the nominal NMPC (T4), which ignores the model error, collides with an obstacle and is infeasible in $2$ of the $200$ steps.

This example mainly illustrates the tightening-aware synthesis of Problem~\ref{prob:rccm}. T3 uses the metric, gain, rate and constants reported in~\cite{higuchi2026contractionbasedmodelpredictivecontrol}. With certificates optimized for its own tightening, it may obtain smaller tubes. Like T3 in Section~\ref{sec:pendulum}, it propagates the length, online with the proportional bound~\cite[(30b)]{higuchi2026contractionbasedmodelpredictivecontrol}, so its tube shrinks towards the target. \rv{With this bound replaced by its maximum, it is the length recursion of Lemma~\ref{lem:energy_vs_length}, so its worst-case tube is never smaller than the energy-based tube for the same $M$ and $K$.}

With the certificate of Problem~\ref{prob:rccm}, the obstacles are enlarged by only $4.28$\,cm in T1 and T2, against $9.55$\,cm in T3. The price is a larger tightening of $u_1,u_2$ ($9.6\%$ \rv{against} $2.7\%$), while $u_3$ is hardly tightened ($0.1\%$ \rv{against} $2.5\%$). Hence, T1 and T2 can plan closer to the obstacles and pass them at $2.2$ and $1.4$\,cm, against $3.6$\,cm for T3. T2 attains a cost of $38.72$, close to the $38.46$ of the NMPC, which collides, while T3 attains $64.32$. T1 needs \rv{$22.0$\,ms} per MPC problem (median), \rv{against $13.9$\,ms for the NMPC}. Since no code is available, T3 is our reimplementation, and its trajectories agree well with~\cite[Fig.~3a]{higuchi2026contractionbasedmodelpredictivecontrol}. \rv{T3 usually reaches its time limit $T_s$, and}~\cite{higuchi2026contractionbasedmodelpredictivecontrol} reports a mean of $13.4$\,ms per optimization for its pendulum example, \rv{so} our computation times for T3 are indicative only.

\section{Conclusion}\label{sec:conlcusions}
This paper presented a discrete-time tube MPC framework based on \rv{RCCMs} that does not require \rv{online computation of} geodesics. \rv{The framework builds on the result} that the robust contraction property and the constraint tightening of RCCMs hold along arbitrary piecewise $C^1$ curves with the same constants as for minimizing geodesics. \rv{Selecting} the nominal initial state of the MPC problem along an energy-admissible curve \rv{yields} recursive feasibility, constraint satisfaction and \rv{ISS} of the true nonlinear system under standard nominal MPC assumptions. \rv{All curves are constructed} by two energy comparisons with a straight line, so that the MPC problem is the only optimization \rv{problem} solved online. \rv{In both examples, the proposed schemes resulted in a smaller tightening of the state constraints than existing contraction-based tube MPC schemes, with computation times of the same order as those of nominal MPC.}

\rv{Future work will address two extensions.} First, the analysis assumes that curves and the integrals along them are evaluated exactly\rv{, and the resulting numerical errors should be incorporated into the analysis.} Second, for learned prediction models such as those in Section~\ref{sec:robot}, a certified data-based bound on the model mismatch would make the guarantees fully rigorous.

% \section*{References}
\bibliographystyle{IEEEtran}
\bibliography{sample}

@article{morari1999model,
  author  = {Morari, Manfred and Lee, Jay H.},
  title   = {Model predictive control: Past, present and future},
  journal = {Comput. Chem. Eng.},
  volume  = {23}, number = {4--5}, pages = {667--682}, year = {1999}}

@book{bookRawlings2017,
  author    = {Rawlings, James B. and Mayne, David Q. and Diehl, Moritz M.},
  title     = {Model Predictive Control: Theory, Computation, and Design},
  edition   = {2nd},
  publisher = {Nob Hill Publishing}, address = {Madison, WI}, year = {2017}}

@book{grune2016nonlinear,
  author    = {Gr{\"u}ne, Lars and Pannek, J{\"u}rgen},
  title     = {Nonlinear Model Predictive Control: Theory and Algorithms},
  edition   = {2nd},
  publisher = {Springer}, address = {Cham}, year = {2017}}

@book{allgower2012nonlinear,
  editor    = {Allg{\"o}wer, Frank and Zheng, Alex},
  title     = {Nonlinear Model Predictive Control},
  publisher = {Birkh{\"a}user}, address = {Basel}, year = {2000}}

@article{MAYNE2000789,
  author  = {Mayne, David Q. and Rawlings, James B. and Rao, Christopher V. and Scokaert, Pierre O. M.},
  title   = {Constrained model predictive control: Stability and optimality},
  journal = {Automatica},
  volume  = {36}, number = {6}, pages = {789--814}, year = {2000}}

@article{scokaert1999suboptimal,
  author  = {Scokaert, Pierre O. M. and Mayne, David Q. and Rawlings, James B.},
  title   = {Suboptimal model predictive control (feasibility implies stability)},
  journal = {IEEE Trans. Autom. Control},
  volume  = {44}, number = {3}, pages = {648--654}, year = {1999}}

@article{hewing2020learning,
  author  = {Hewing, Lukas and Wabersich, Kim P. and Menner, Marcel and Zeilinger, Melanie N.},
  title   = {Learning-based model predictive control: Toward safe learning in control},
  journal = {Annu. Rev. Control Robot. Auton. Syst.},
  volume  = {3}, pages = {269--296}, year = {2020}}

@article{verheijen2023handbook,
  author  = {Verheijen, P. C. N. and Breschi, Valentina and Lazar, Mircea},
  title   = {Handbook of linear data-driven predictive control: Theory, implementation and design},
  journal = {Annu. Rev. Control},
  volume  = {56}, pages = {100914}, year = {2023}}

@inproceedings{coulson2019data,
  author    = {Coulson, Jeremy and Lygeros, John and D{\"o}rfler, Florian},
  title     = {Data-enabled predictive control: In the shallows of the {DeePC}},
  booktitle = {Proc. Eur. Control Conf. (ECC)},
  pages     = {307--312}, year = {2019}}

@article{berberich2020data,
  author  = {Berberich, Julian and K{\"o}hler, Johannes and M{\"u}ller, Matthias A. and Allg{\"o}wer, Frank},
  title   = {Data-driven model predictive control with stability and robustness guarantees},
  journal = {IEEE Trans. Autom. Control},
  volume  = {66}, number = {4}, pages = {1702--1717}, year = {2021}}

@article{korda2018linear,
  author  = {Korda, Milan and Mezi{\'c}, Igor},
  title   = {Linear predictors for nonlinear dynamical systems: {Koopman} operator meets model predictive control},
  journal = {Automatica},
  volume  = {93}, pages = {149--160}, year = {2018}}

@inproceedings{lazar2024basis,
  author    = {Lazar, Mircea},
  title     = {Basis-functions nonlinear data-enabled predictive control: Consistent and computationally efficient formulations},
  booktitle = {Proc. Eur. Control Conf. (ECC)},
  pages     = {888--893}, year = {2024}}

@inproceedings{deJong2024Koopman,
  author    = {de Jong, Thomas and Breschi, Valentina and Schoukens, Maarten and Lazar, Mircea},
  title     = {{Koopman} data-driven predictive control with robust stability and recursive feasibility guarantees},
  booktitle = {Proc. IEEE Conf. Decis. Control (CDC)},
  pages     = {140--145}, year = {2024}}

@article{scokaert1995stability,
  author  = {Scokaert, Pierre O. M. and Rawlings, James B.},
  title   = {Stability of model predictive control under perturbations},
  journal = {IFAC Proc. Vol.},
  volume  = {28}, number = {14}, pages = {19--24}, year = {1995}}

@inproceedings{marruedo2002stability,
  author    = {Limon Marruedo, Daniel and Alamo, Teodoro and Camacho, Eduardo F.},
  title     = {Stability analysis of systems with bounded additive uncertainties based on invariant sets: Stability and feasibility of {MPC}},
  booktitle = {Proc. Amer. Control Conf. (ACC)},
  pages     = {364--369}, year = {2002}}

@article{GRIMM20041729,
  author  = {Grimm, Gene and Messina, Michael J. and Tuna, Sezai E. and Teel, Andrew R.},
  title   = {Examples when nonlinear model predictive control is nonrobust},
  journal = {Automatica},
  volume  = {40}, number = {10}, pages = {1729--1738}, year = {2004}}

@article{LANGSON2004125,
  author  = {Langson, W. and Chryssochoos, Ioannis and Rakovi{\'c}, Sa{\v{s}}a V. and Mayne, David Q.},
  title   = {Robust model predictive control using tubes},
  journal = {Automatica},
  volume  = {40}, number = {1}, pages = {125--133}, year = {2004}}

@article{mayne2005robust,
  author  = {Mayne, David Q. and Seron, Mar{\'i}a M. and Rakovi{\'c}, Sa{\v{s}}a V.},
  title   = {Robust model predictive control of constrained linear systems with bounded disturbances},
  journal = {Automatica},
  volume  = {41}, number = {2}, pages = {219--224}, year = {2005}}

@article{mayne2011tube,
  author  = {Mayne, David Q. and Kerrigan, Eric C. and van Wyk, E. J. and Falugi, Paola},
  title   = {Tube-based robust nonlinear model predictive control},
  journal = {Int. J. Robust Nonlinear Control},
  volume  = {21}, number = {11}, pages = {1341--1353}, year = {2011}}

@inproceedings{Bayer2013,
  author    = {Bayer, Florian and B{\"u}rger, Mathias and Allg{\"o}wer, Frank},
  title     = {Discrete-time incremental {ISS}: A framework for robust {NMPC}},
  booktitle = {Proc. Eur. Control Conf. (ECC)},
  pages     = {2068--2073}, year = {2013}}

@article{kohler2020computationally,
  author  = {K{\"o}hler, Johannes and Soloperto, Raffaele and M{\"u}ller, Matthias A. and Allg{\"o}wer, Frank},
  title   = {A computationally efficient robust model predictive control framework for uncertain nonlinear systems},
  journal = {IEEE Trans. Autom. Control},
  volume  = {66}, number = {2}, pages = {794--801}, year = {2021}}

@article{kohler2022recursively,
  author  = {K{\"o}hler, Johannes and Zeilinger, Melanie N.},
  title   = {Recursively feasible stochastic predictive control using an interpolating initial state constraint},
  journal = {IEEE Control Syst. Lett.},
  volume  = {6}, pages = {2743--2748}, year = {2022}}

@article{schluter2022stochastic,
  author  = {Schl{\"u}ter, Henning and Allg{\"o}wer, Frank},
  title   = {Stochastic model predictive control using initial state optimization},
  journal = {IFAC-PapersOnLine},
  volume  = {55}, number = {30}, pages = {454--459}, year = {2022}}

@article{LOHMILLER1998683,
  author  = {Lohmiller, Winfried and Slotine, Jean-Jacques E.},
  title   = {On contraction analysis for non-linear systems},
  journal = {Automatica},
  volume  = {34}, number = {6}, pages = {683--696}, year = {1998}}

@article{manchester2017control,
  author  = {Manchester, Ian R. and Slotine, Jean-Jacques E.},
  title   = {Control contraction metrics: Convex and intrinsic criteria for nonlinear feedback design},
  journal = {IEEE Trans. Autom. Control},
  volume  = {62}, number = {6}, pages = {3046--3053}, year = {2017}}

@article{wei2021control,
  author  = {Wei, Lai and McCloy, Ryan and Bao, Jie},
  title   = {Control contraction metric synthesis for discrete-time nonlinear systems},
  journal = {IFAC-PapersOnLine},
  volume  = {54}, number = {3}, pages = {661--666}, year = {2021}}

@article{manchester2018robust,
  author  = {Manchester, Ian R. and Slotine, Jean-Jacques E.},
  title   = {Robust control contraction metrics: A convex approach to nonlinear state-feedback {$\mathcal{H}_\infty$} control},
  journal = {IEEE Control Syst. Lett.},
  volume  = {2}, number = {3}, pages = {333--338}, year = {2018}}

@article{singh2023robust,
  author  = {Singh, Sumeet and Landry, Benoit and Majumdar, Anirudha and Slotine, Jean-Jacques and Pavone, Marco},
  title   = {Robust feedback motion planning via contraction theory},
  journal = {Int. J. Robot. Res.},
  volume  = {42}, number = {9}, pages = {655--688}, year = {2023}}

@article{ZhaoGridding,
  author  = {Zhao, Pan and Lakshmanan, Arun and Ackerman, Kasey and Gahlawat, Aditya and Pavone, Marco and Hovakimyan, Naira},
  title   = {Tube-certified trajectory tracking for nonlinear systems with robust control contraction metrics},
  journal = {IEEE Robot. Autom. Lett.},
  volume  = {7}, number = {2}, pages = {5528--5535}, year = {2022}}

@article{sasfi2023robust,
  author  = {Sasfi, Andr{\'a}s and Zeilinger, Melanie N. and K{\"o}hler, Johannes},
  title   = {Robust adaptive {MPC} using control contraction metrics},
  journal = {Automatica},
  volume  = {155}, pages = {111169}, year = {2023}}

@inproceedings{YangCTubeDT2024,
  author    = {Guo, Yang and Sauerteig, Philipp and Streif, Stefan},
  title     = {Tube-based {MPC} for two-timescale discrete-time nonlinear processes with robust control contraction metrics},
  booktitle = {Proc. IEEE Conf. Decis. Control (CDC)},
  pages     = {5527--5532}, year = {2024}}

@inproceedings{leung2017nonlinear,
  author    = {Leung, Karen and Manchester, Ian R.},
  title     = {Nonlinear stabilization via control contraction metrics: A pseudospectral approach for computing geodesics},
  booktitle = {Proc. Amer. Control Conf. (ACC)},
  pages     = {1284--1289}, year = {2017}}

@inproceedings{wang2020continuous,
  author    = {Wang, Ruigang and Manchester, Ian R.},
  title     = {Continuous-time dynamic realization for nonlinear stabilization via control contraction metrics},
  booktitle = {Proc. Amer. Control Conf. (ACC)},
  pages     = {1619--1624}, year = {2020}}

@article{wei2022discrete,
  author  = {Wei, Lai and McCloy, Ryan and Bao, Jie and Cranney, Jesse},
  title   = {Discrete-time contraction constrained nonlinear model predictive control using graph-based geodesic computation},
  journal = {AIChE J.},
  volume  = {68}, number = {11}, pages = {e17830}, year = {2022}}

@book{lee2018introduction,
  author    = {Lee, John M.},
  title     = {Introduction to {Riemannian} Manifolds},
  edition   = {2nd},
  publisher = {Springer}, address = {Cham}, year = {2018}}

@article{JIANG2001857,
  author  = {Jiang, Zhong-Ping and Wang, Yuan},
  title   = {Input-to-state stability for discrete-time nonlinear systems},
  journal = {Automatica},
  volume  = {37}, number = {6}, pages = {857--869}, year = {2001}}

@article{magni2006regional,
  author  = {Magni, Lalo and Raimondo, Davide M. and Scattolini, Riccardo},
  title   = {Regional input-to-state stability for nonlinear model predictive control},
  journal = {IEEE Trans. Autom. Control},
  volume  = {51}, number = {9}, pages = {1548--1553}, year = {2006}}

@article{JIANG200249,
  author  = {Jiang, Zhong-Ping and Wang, Yuan},
  title   = {A converse {Lyapunov} theorem for discrete-time systems with disturbances},
  journal = {Syst. Control Lett.},
  volume  = {45}, number = {1}, pages = {49--58}, year = {2002}}

@inproceedings{gong2009chebyshev,
  author    = {Gong, Qi and Ross, I. Michael and Fahroo, Fariba},
  title     = {A {Chebyshev} pseudospectral method for nonlinear constrained optimal control problems},
  booktitle = {Proc. IEEE Conf. Decis. Control (CDC)},
  pages     = {5057--5062}, year = {2009}}

@article{trefethen2008gauss,
  author  = {Trefethen, Lloyd N.},
  title   = {Is {Gauss} quadrature better than {Clenshaw--Curtis}?},
  journal = {SIAM Rev.},
  volume  = {50}, number = {1}, pages = {67--87}, year = {2008}}

@inproceedings{lofberg2004yalmip,
  author    = {L{\"o}fberg, Johan},
  title     = {{YALMIP}: A toolbox for modeling and optimization in {MATLAB}},
  booktitle = {Proc. IEEE Int. Symp. Comput. Aided Control Syst. Des. (CACSD)},
  pages     = {284--289}, year = {2004}}

@article{sNMPC2022,
  author  = {Ey{\"u}bo{\u{g}}lu, Mert and Lazar, Mircea},
  title   = {{sNMPC}: A {MATLAB} toolbox for computing stabilizing terminal costs and sets},
  journal = {IFAC-PapersOnLine},
  volume  = {55}, number = {30}, pages = {19--24}, year = {2022}}

@article{Andersson2019casadi,
  author  = {Andersson, Joel A. E. and Gillis, Joris and Horn, Greg and Rawlings, James B. and Diehl, Moritz},
  title   = {{CasADi}: A software framework for nonlinear optimization and optimal control},
  journal = {Math. Program. Comput.},
  volume  = {11}, number = {1}, pages = {1--36}, year = {2019}}

@article{Waechter2006ipopt,
  author  = {W{\"a}chter, Andreas and Biegler, Lorenz T.},
  title   = {On the implementation of an interior-point filter line-search algorithm for large-scale nonlinear programming},
  journal = {Math. Program.},
  volume  = {106}, number = {1}, pages = {25--57}, year = {2006}}

@misc{deJong2026tube,
  author       = {de Jong, Thomas O. and Lazar, Mircea},
  title        = {Tube {MPC} for bilinear {Koopman} models using robust control contraction metrics},
  howpublished = {arXiv:2607.29538}, year = {2026}}

@misc{higuchi2026bilinear,
  author       = {Higuchi, Yuki and Sato, Kazuhiro},
  title        = {Bilinear {Koopman}-based robust model predictive control for unknown nonlinear systems via contraction metrics},
  howpublished = {arXiv:2607.25658}, year = {2026}}

@misc{higuchi2026contractionbasedmodelpredictivecontrol,
  author       = {Higuchi, Yuki and Sato, Kazuhiro},
  title        = {Contraction-based model predictive control using bilinear {Koopman} realizations with proportional error bounds},
  howpublished = {arXiv:2609.34844}, year = {2026}}

@article{SafEDMD2026,
  author  = {Str{\"a}sser, Robin and Schaller, Manuel and Worthmann, Karl and Berberich, Julian and Allg{\"o}wer, Frank},
  title   = {{SafEDMD}: A {Koopman}-based data-driven controller design framework for nonlinear dynamical systems},
  journal = {Automatica},
  volume  = {185}, pages = {112732}, year = {2026}}

\appendices 
\section{Proof of Theorem~\ref{thrm:robust_contraction}}\label{app:Theorem1}
\begin{proof}
For completeness, we present an adapted version of the proof from \cite[Theorem~1]{YangCTubeDT2024}. For notational convenience, we omit the argument $s$\rv{. Here,} $W^+$ and $M^+$ are evaluated at $\gamma^{\mathrm{p}}_{k+1}(s)$, $W$, $M$, $K$ and $Y$ at $\gamma_k(s)$, $A$ and $B$ in \eqref{eqn:differential_dynamics} at $(\gamma_k(s),\gamma^u_k(s))$, and $\gamma_k'$, $(\gamma^u_k)'$ and $\gamma^{\mathrm{p}\prime}_{k+1}$ at $s$.

Since $\mathbb{W}$ is convex by \eqref{eqn:disturbance_bounds} and $0,w_k\in\mathbb{W}$, it follows that $s w_k \in\mathbb{W}$ for all $s\in[0,1]$. The curve \eqref{eqn:propagated_curve} \rv{satisfies $\gamma^{\mathrm{p}}_{k+1}(0)=\bar{x}_{k+1}$ and $\gamma^{\mathrm{p}}_{k+1}(1)=x_{k+1}$,}
which follows from $(\gamma_k(0),\gamma_k^u(0))=(\bar{x}_k,\bar{u}_k)$ and $(\gamma_k(1),\gamma_k^u(1))=(x_k,u_k)$. Since $\gamma_k$ is piecewise $C^1$ and $K$ is continuous, $\gamma^u_k$ in \eqref{eqn:feedback_1} is continuous and piecewise $C^1$, with the same breakpoints as $\gamma_k$. Since $f$ is continuously differentiable, the curve $\gamma^{\mathrm{p}}_{k+1}$ is piecewise $C^1$. \nb{Moreover, $\gamma^{\mathrm{p}}_{k+1}(s)\in\mathbb{X}_{\mathrm M}\subseteq\Omega$ for all $s\in[0,1]$ by Assumption~\ref{assm:metric_bounds}, since $(\gamma_k(s),\gamma^u_k(s),s w_k)\in\mathbb{X}\times\mathbb{U}\times\mathbb{W}$. Hence, $\gamma^{\mathrm{p}}_{k+1}\in\Gamma(\bar{x}_{k+1},x_{k+1})$.}

Next, for all but finitely many $s\in[0,1]$, we differentiate \eqref{eqn:propagated_curve} with respect to \(s\) and use the chain rule to obtain
\begin{align*}
    \gamma^{\mathrm{p}\prime}_{k+1}
    =
    A\,\gamma_k'
    +
    B\,(\gamma^u_k)'
    +
   G w_k.
\end{align*}
\rv{Since $(\gamma^u_k)'=K\,\gamma_k'$ by~\eqref{eqn:feedback_1}, this gives}
\begin{align}\label{eqn:differentiated_curve}
    \gamma^{\mathrm{p}\prime}_{k+1}
    =
    (A + BK)\,
    \gamma_k'
    + G w_k.
\end{align}
Next, since $\gamma_k(s)\in\mathbb{X}$, $\gamma^u_k(s)\in\mathbb{U}$, and $s w_k \in\mathbb{W}$ for all $s\in[0,1]$, inequality \eqref{eqn:metric_inequality} \rv{holds at $(x,u,w)=(\gamma_k(s),\gamma^u_k(s),s w_k)$, which gives}
\begin{align*}
    \begin{bmatrix}
    W^+ & A W + B Y & G \\
    * & (1-\alpha) W  & 0 \\
    * & * & D
\end{bmatrix}
\succeq 0. 
\end{align*}
Applying the congruence transformation with $\diag(I,M,I)$ yields
$$
\begin{bmatrix}
    W^+ & A + B K & G \\
    * & (1-\alpha)M & 0 \\
    * & * & D
\end{bmatrix}
\succeq 0,
$$
where we used the identities \(M(x)=W^{-1}(x)\) and \(K(x)=Y(x)M(x)\). Applying the Schur complement with respect to $W^{+}\succ 0$ and subsequently multiplying both sides of the resulting inequality by $-1$, gives
$$
\begin{bmatrix}
  A_{\text{cl}}^\top M^{+}  A_{\text{cl}} - (1-\alpha) M  &
    A_{\text{cl}}^\top M^+ G\\
   * &
  G^\top M^+ G - D
\end{bmatrix}
\preceq 0,
$$
where $ A_{\text{cl}}:= A+BK$. Next, for all but finitely many $s\in[0,1]$, multiply this expression from the right with $\col\left(\gamma_k', w_k \right)$ and from the left with its transpose. Then, by using \eqref{eqn:differentiated_curve}, this gives
\begin{align*}
(\gamma^{\mathrm{p}\prime}_{k+1})^{\top} M^+\,
\gamma^{\mathrm{p}\prime}_{k+1}\leq
(1-\alpha)
(\gamma^{\prime}_{k})^{\top} M\,\gamma^{\prime}_{k}
+ w_k^\top D w_k.
\end{align*}
Integrating this inequality with respect to \(s\) over each interval of the partition on which $\gamma_k$ and $\gamma^{\mathrm{p}}_{k+1}$ are $C^1$, summing the results, and using the definition of the Riemannian energy in \eqref{eqn:riemannian_energy} yields inequality \eqref{eqn:robust_property}.
\end{proof}

\section{Numerical Implementation}\label{app:implementation}
In Section~\ref{sec:example}, every curve $c:[0,1]\to\mathbb{R}^{n_x}$ is represented by
a Chebyshev polynomial of degree $N_\gamma$,
\begin{equation}\label{eqn:cheb_curve}
c(s)=\mathbf{C}\,\mathbf{T}(s),\qquad c'(s)=\mathbf{C}\,\mathbf{T}_d(s),
\end{equation}
with coefficient matrix $\mathbf{C}\in\mathbb{R}^{n_x\times(N_\gamma+1)}$,
$\mathbf{T}(s):=\operatorname{col}(T_0(s),\dots,T_{N_\gamma}(s))$,
$T_j(s):=\cos(j\cos^{-1}(2s-1))$ and $\mathbf{T}_d:=\tfrac{d}{ds}\mathbf{T}$. A straight
line~\eqref{eqn:line} has coefficients
$\big[\tfrac12(a+b),\ \tfrac12(b-a),\ 0,\dots,0\big]$. Integrals over $[0,1]$ are
evaluated with Clenshaw--Curtis quadrature~\cite{trefethen2008gauss}
with nodes $s_q:=\tfrac12(1-\cos(\pi q/N_w))$ and positive weights $\varpi_q$,
$q\in\mathbb{I}_{[0,N_w]}$, so that the energy~\eqref{eqn:riemannian_energy} becomes
\begin{equation}\label{eqn:energy_quad}
\hat E(c)=\sum_{q=0}^{N_w}\varpi_q\,c'(s_q)^\top M\big(c(s_q)\big)\,c'(s_q).
\end{equation}

The propagated curve~\eqref{eqn:propagated_curve} is
evaluated at the nodes, together with its derivative,
\begin{align}
\gamma^{\mathrm{p}}_k(s_q)&=f\big(\gamma_{k-1}(s_q),\gamma^u_{k-1}(s_q)\big)+  s_q G w_{k-1},
\label{eqn:prop_values}\\
\gamma^{\mathrm{p}\prime}_k(s_q)&=\big(A_q+B_qK_q\big)\,\gamma'_{k-1}(s_q)+G w_{k-1},
\label{eqn:prop_derivatives}
\end{align}
with $A_q$, $B_q$, $K_q$ evaluated at $(\gamma_{k-1}(s_q),\gamma^u_{k-1}(s_q))$. Its
coefficients follow from matching these values and derivatives\rv{, collected in}
\begin{align*}
\bar\Gamma_k&:=\big[\gamma^{\mathrm{p}}_k(s_0),\dots,\gamma^{\mathrm{p}}_k(s_{N_w}),\
\gamma^{\mathrm{p}\prime}_k(s_0),\dots,\gamma^{\mathrm{p}\prime}_k(s_{N_w})\big],\\
\bar{\mathcal T}&:=\big[\mathbf{T}(s_0),\dots,\mathbf{T}(s_{N_w}),\
\mathbf{T}_d(s_0),\dots,\mathbf{T}_d(s_{N_w})\big].
\end{align*}
With $N_\gamma=2N_w+1$, $\bar{\mathcal T}$ is square and invertible, since Hermite
interpolation at distinct nodes is unique. The polynomial that matches all values
and derivatives of $\gamma^{\mathrm{p}}_k$ at the nodes is
\begin{equation}\label{eqn:hermite}
\gamma^{\mathrm{ip}}_k(s):=\mathbf{C}^{\mathrm{ip}}_k\mathbf{T}(s),\qquad
\mathbf{C}^{\mathrm{ip}}_k:=\bar\Gamma_k\bar{\mathcal T}^{-1},
\end{equation}
where $\bar{\mathcal T}^{-1}$ is computed offline. Since~\eqref{eqn:energy_quad} only uses node values and derivatives, $\hat E(\gamma^{\mathrm{ip}}_k)=\hat E(\gamma^{\mathrm{p}}_k)$. The rules~\eqref{eqn:init_rule} and~\eqref{eqn:feedback_rule} are implemented with $\hat E$ in place of $E$ and, in~\eqref{eqn:init_rule}, with $\gamma^{\mathrm{ip}}_k$ in place of $\gamma^{\mathrm{p}}_k$. Here, $\gamma_0$ is the straight line of Remark~\ref{rem:selections}. Let $\mathbf{C}_k$ denote the coefficient matrix of $\gamma^{\mathrm{init}}_k$, \rv{that is,} $\mathbf{C}_k=\mathbf{C}^{\mathrm{ip}}_k$ or the coefficients of the line. Then constraint~\eqref{eqn:prob2_c6} becomes the polynomial equation $\bar x_{0|k}=\mathbf{C}_k\mathbf{T}(\eta_k)$. The tail~\eqref{eqn:tail} is again a polynomial of degree $N_\gamma$. Its coefficients follow from~\eqref{eqn:hermite}, with the node values $\mathbf{C}_k\mathbf{T}(\phi_k(s_q))$ and derivatives $(1-\eta^*_k)\mathbf{C}_k\mathbf{T}_d(\phi_k(s_q))$ in place of $\bar\Gamma_k$, where $\phi_k(s):=\eta^*_k+s(1-\eta^*_k)$. \rv{The input curve~\eqref{eqn:feedback_input} is evaluated, after the substitution $\tau=s\sigma$, with Clenshaw--Curtis quadrature on $2N_w+1$ nodes $r_q$ with weights $\varpi^u_q$, which is exact for constant $K$,
\begin{subequations}\label{eqn:input_quad}
    \begin{align}
\gamma^u_k(s)& =\bar u^*_{0|k}+s\sum_{q=0}^{2N_w}\varpi^u_q\,
K\big(\gamma_k(s\,r_q)\big)\,\gamma'_k(s\,r_q),\\
u_k &=\gamma^u_k(1),
\end{align}
\end{subequations}}
and its values at the nodes are stored for the propagation at the next time instant.

\begin{IEEEbiography}[{\includegraphics[width=\linewidth,height=1.25in,clip,keepaspectratio,trim=0pt 0pt 0pt 0pt]{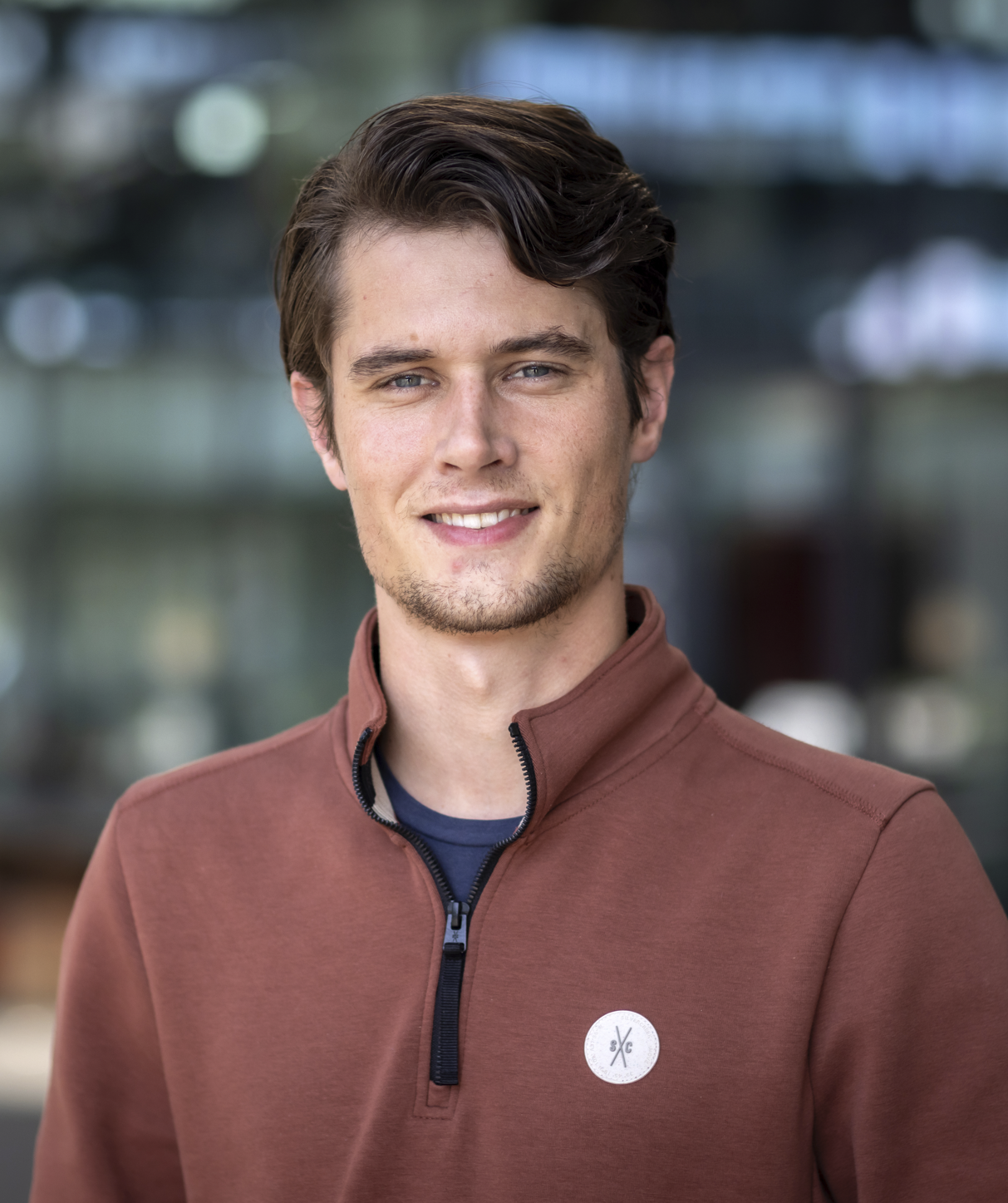}}]{Thomas O. de Jong}{\space}(Student Member, IEEE)
received the B.S. degree in Mechanical Engineering from Eindhoven University of Technology, Eindhoven, The Netherlands, in 2021 and the M.S. degree in Systems and Control from Eindhoven University of Technology, Eindhoven, The Netherlands, in 2023, graduating cum laude. He is currently pursuing the Ph.D. degree in Systems and Control at Eindhoven University of Technology, Eindhoven, The Netherlands.
\end{IEEEbiography}

\begin{IEEEbiography}[{\includegraphics[width=\linewidth,height=1.25in,clip,keepaspectratio,trim=0pt 0pt 0pt 0pt]{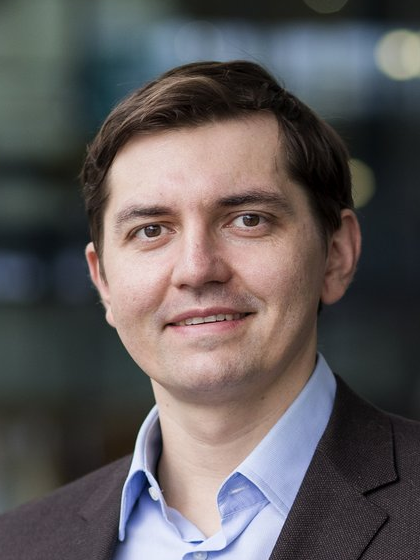}}]{Mircea Lazar}{\space}(Senior Member, IEEE) \rv{received the Ph.D. degree in control systems from Eindhoven University of Technology (TU/e), The Netherlands, in 2006. He is a Full Professor on Constrained Control of Complex Systems at the Department of Electrical Engineering, TU/e. His research interests include model predictive control and Koopman operator theory for data-driven control. He chairs the IFAC Technical Committee 2.3 on Non-Linear Control Systems and is an Associate Editor of the IEEE Transactions on Automatic Control.}
\end{IEEEbiography}

\end{document}